\documentclass[11pt,fleqn]{article}
\usepackage[letterpaper,left=.9in,right=.9in,top=.91in,bottom=.84in,
 headheight=13pt,headsep=12pt,footskip=25pt]{geometry}
\usepackage[T1]{fontenc}
\usepackage{amsmath,amsthm}
\usepackage[nofontspec]{XCharter}
\usepackage[charter]{newtxmath}
\usepackage{fancyhdr,xcolor}
\definecolor{refblue}{HTML}{0080AC}
\usepackage[colorlinks=true,allcolors=refblue]{hyperref}
\renewcommand{\geq}{\geqslant}
\renewcommand{\leq}{\leqslant}

\fancypagestyle{opening}{\fancyhf{}\fancyfoot[C]{\footnotesize\thepage}}
\newtheoremstyle{journal}{\baselineskip}{\baselineskip}{\itshape}{}{\bfseries}{.}{.5em}{}
\theoremstyle{journal}
\newtheorem{theorem}{Theorem}
\newtheorem{lemma}[theorem]{Lemma}
\newtheorem{proposition}[theorem]{Proposition}
\makeatletter
\renewcommand{\qed}{\ifmmode\quad\hbox{\qedsymbol}\else
  \unskip\penalty\@M\hskip1em\hbox{\qedsymbol}\fi}
\renewenvironment{proof}[1][\proofname]{%
  \par\pushQED{\qed}\normalfont\topsep\baselineskip\relax
  \trivlist\item[\hskip\labelsep\bfseries #1\@addpunct{.}]\ignorespaces
}{\popQED\endtrivlist\@endpefalse}
\definecolor{revieworange}{HTML}{9C4006}

\renewcommand{\@seccntformat}[1]{\csname the#1\endcsname.\enspace}
\renewcommand{\section}{\@startsection{section}{1}{\z@}%
  {1.02\baselineskip plus 2pt minus 1pt}{.96\baselineskip plus 1pt minus 1pt}{\normalfont\bfseries}}
\renewcommand{\subsection}{\@startsection{subsection}{2}{\z@}%
  {.96\baselineskip plus 2pt minus 1pt}{.90\baselineskip plus 1pt minus 1pt}{\normalfont\itshape}}
\newcommand{\authornote}[1]{\textsuperscript{\textit{\@alph{#1}}}}
\newcommand{\email}[1]{\href{mailto:#1}{\textup{#1}}}
\newcommand{\authornotes}{}
\newcommand{\authortext}[2]{\g@addto@macro\authornotes{\noindent\authornote{#1}\,#2\par}}
\renewcommand{\maketitle}{%
  \thispagestyle{opening}
  \begingroup\parindent=0pt
    \def\and{\unskip,\enspace}%
    {\fontsize{18.5}{22}\selectfont\raggedright\@title\par}%
    \vskip6pt{\fontsize{13.8}{16}\selectfont\@author\par}%
    \vskip4pt{\footnotesize\itshape\authornotes}%
  \endgroup}
\newcommand{\MSC}[1]{\def\subjectcodes{#1}}
\newcommand{\keywords}[1]{\def\keywordlist{#1}}
\newcommand{\metatitle}[1]{%
  {\normalsize\scshape #1\par}\vspace{6pt}\hrule height .35pt\vspace{5pt}}
\renewenvironment{abstract}{%
  \par\vskip 8pt\hrule height .65pt\vskip 7pt\noindent
  \begin{minipage}[t]{.306\linewidth}
    \metatitle{a\,r\,t\,i\,c\,l\,e\enspace i\,n\,f\,o}
    \footnotesize\raggedright
    \itshape Keywords:\par\upshape\keywordlist\par\vskip5pt
    \itshape Mathematics Subject Classifications:\par
    \upshape\subjectcodes
  \end{minipage}\hfill
  \begin{minipage}[t]{.634\linewidth}
    \metatitle{a\,b\,s\,t\,r\,a\,c\,t}
    \small\noindent\ignorespaces}
  {\par\end{minipage}\par\vskip 7pt\hrule height .65pt\vskip 2pt}
\makeatother

\usepackage{mathtools,booktabs,array}
\usepackage{graphicx,tikz,enumitem,needspace,microtype}
\usetikzlibrary{arrows.meta,decorations.markings}
\tikzset{stripwalk/.style={draw=violetink,line width=1.4pt}}

\definecolor{violetink}{HTML}{4F2F88}
\definecolor{teal}{HTML}{006B65}
\hypersetup{bookmarksnumbered=true,bookmarksdepth=3,
  pdfauthor={Alexander Metzger and Austin Ulrigg},
  pdftitle={The Genus of a Complete Graph Minus a Hamiltonian Cycle}}
\newcommand{\Z}{\mathbb Z}
\newcommand{\ga}{\gamma}
\newcommand{\ceil}[1]{\left\lceil#1\right\rceil}
\setlist{topsep=5pt,itemsep=2pt,parsep=0pt,leftmargin=2em}
\setlist[itemize]{label=\(\bullet\)}
\setlist[enumerate]{label=(\arabic*)}
\newcommand{\compactdisplays}[1][6pt]{%
  \setlength{\abovedisplayskip}{#1 plus 2pt minus 2pt}%
  \setlength{\belowdisplayskip}{\abovedisplayskip}%
  \setlength{\belowdisplayshortskip}{4pt plus 2pt minus 1pt}}

\newenvironment{currenttable}{%
  \par\addvspace{8pt}\noindent\begin{minipage}{\linewidth}
  \centering\small\setlength{\tabcolsep}{9pt}\renewcommand{\arraystretch}{1.16}}%
  {\end{minipage}\par\addvspace{8pt}}
\definecolor{stripviolet}{HTML}{4F2F88}
\definecolor{outline}{HTML}{241F2D}

\newcommand{\stripcomparison}{%
  \par\addvspace{11pt}
  \noindent\begin{minipage}{\linewidth}\centering
  \refstepcounter{figure}\label{figure:strip}%
  \pdfbookmark[2]{Figure \thefigure. Inserting a vertex into a strip of triangles}{diagram-strip}%
  \begin{tikzpicture}[x=1mm,y=1mm,line cap=round,line join=round,
      font=\small,text=ink,inner sep=0pt,outer sep=0pt,
      rim/.style={draw=ink,line width=.72pt},
      interior/.style={draw=stripviolet,line width=.93pt},
      spoke/.style={draw=insertiongold,line width=.93pt},
      panelarrow/.style={draw=ink,-{Stealth[length=5.6pt,width=4.65pt]},line width=.73pt}]
    \definecolor{insertiongold}{HTML}{936A00}
    \foreach \stage in {0,1,2}{
      \begin{scope}[xshift=\stage*55.5mm]
        \foreach \i/\xx/\yy in {2/-20.4/-5.5,3/-17.6/7.5,4/-12.3/-9.6,
          5/-7.7/11,6/-2.5/-11.55,7/2.5/11.55,8/7.7/-11,
          9/12.3/9.6,10/17.6/-7.5,11/20.4/5.5}
          \coordinate (v\i) at (\xx,\yy);
        \def\boundary{(v2)--(v3)--(v5)--(v7)--(v9)--(v11)--(v10)--(v8)--(v6)--(v4)--cycle}
        \ifcase\stage
          \fill[stripviolet!4] \boundary;
          \foreach \a/\b/\c in {2/3/4,4/5/6,6/7/8,8/9/10}
            \fill[stripviolet!11] (v\a)--(v\b)--(v\c)--cycle;
          \draw[interior] (v3)--(v4)--(v5)--(v6)--(v7)--(v8)--(v9)--(v10);
        \or
          \fill[ink!3] \boundary;
          \node[font=\large] at (0,0) {$F$};
        \or
          \fill[insertiongold!5] \boundary;
          \foreach \i in {2,...,11} \draw[spoke] (0,0)--(v\i);
          \fill[ink] (0,0) circle[radius=1.85pt];
          \node at (-1.6,7.1) {$x$};
        \fi
        \draw[rim] \boundary;
        \foreach \i in {2,...,11}{
          \fill[ink] (v\i) circle[radius=1.55pt];
          \ifnum\stage=1\relax\else
            \ifodd\i \node[above=4.6pt] at (v\i) {$v_{\i}$};
            \else    \node[below=4.6pt] at (v\i) {$v_{\i}$};\fi
          \fi}
      \end{scope}}
    \foreach \i in {0,1}
      \draw[panelarrow] ({55.5*\i+23.2},0)--({55.5*\i+32.3},0);
  \end{tikzpicture}
  \par\medskip
  \footnotesize\textbf{Fig.~\thefigure.}\enspace
  Deleting the interior edges of the strip and inserting \(x\) in \(F\).
  \end{minipage}\par\addvspace{11pt}}

\newcommand{\sect}[1]{\journalref{Section}{#1}}

\definecolor{ink}{HTML}{241F2D}
\definecolor{midblue}{HTML}{355BB2}
\title{The Genus of a Complete Graph\\Minus a Hamiltonian Cycle}
\author{Alexander Metzger\authornote{1} \and Austin Ulrigg\authornote{2}}
\authortext{1}{Department of Electrical Engineering and Computer Sciences,
  University of California, Berkeley,\newline
  The Gateway, 2300 Hearst Avenue, Berkeley, CA~94703, United States of America
  (\email{alexmetzger@berkeley.edu}).}
\authortext{2}{Department of Mathematics, University of Washington,
  Box~354350, C-138 Padelford Hall, Seattle, WA~98195-4350,\newline
  United States of America (\email{austinul@uw.edu}).
  Corresponding author. Currently an independent researcher.}
\hypersetup{pdfkeywords={\keywordlist}}
\MSC{05C10}

\newcommand{\journalref}[2]{\hyperref[#2]{#1~\ref*{#2}}}
\begin{document}
\maketitle

\begin{abstract}
We answer a question of Arthur White by determining the orientable
genus of the graph obtained from \(K_n\) by deleting the edges of
a Hamiltonian cycle \(C_n\). We prove that
\(\gamma(K_n-C_n)=\lceil(n^2-9n+12)/12\rceil\)
for all \(n\geq 3\) with precisely two exceptions,
\(\gamma(K_7-C_7)=1\) and \(\gamma(K_{10}-C_{10})=3\).
The cases \(n\equiv 0,9\pmod{12}\) were previously settled.
We settle the remaining ten residue classes using current graphs with the same modification of a Jungerman ladder.
\end{abstract}

\section{Introduction}\label{sec:intro}
In 1890, Heawood~\cite{Heawood} gave an upper bound on the number of colors needed for a map on an orientable surface of positive genus and proved that the bound is attained on the torus. He titled the paper \emph{Map-colour theorem}, but for the other surfaces, in Ringel's words~\cite{Ringel}, ``he forgot to prove it.'' If Heawood's bound for a given surface is $n$, since no two vertices of $K_n$ can receive the same color, an embedding of $K_n$ in that surface would show that the bound is attained. This led to the problem of determining the orientable genus of $K_n$, which Ringel and Youngs solved in 1968~\cite{Ringel,RingelYoungs}.

What happens to the genus of $K_n$ if we remove the edges of a Hamiltonian cycle? Arthur White submitted this question to Archdeacon's collection of problems in topological graph theory~\cite{Archdeacon}.\footnote{Archdeacon wrote that Plummer apparently suggested the question to White, adding, ``but I do not know why he was interested.''}

We write $\ga(G)$ for the least genus of a closed orientable surface in which $G$ embeds. For $n\geq5$, $K_n-C_n$ is connected and each vertex has degree $n-3$, so Euler's formula gives
\begin{equation}\label{eq:lower}
\ga(K_n-C_n)\geq L(n):=\ceil{\frac{n^2-9n+12}{12}}.
\end{equation}
Archdeacon gives $L(n)$ as the conjectured genus, with
possible small exceptions. White noted that equality holds
for $n=8,9$ but fails for $n=7$, and suggested using current
graphs. For $n\geq8$, Weisstein~\cite{OEIS} records the conjecture
that the only exception is $n=10$, with genus three.

When $n\equiv0,9\pmod{12}$, an embedding attains~\eqref{eq:lower} exactly when every face is a triangle. In 1973, Gross and Alpert~\cite{GA} obtained the class $n=12s+9$ from a current graph that Youngs had used for the map-coloring problem~\cite{YoungsCases}. Sun~\cite[Section~6.1]{Sun} obtained the class $n=12s$ for $s\geq2$ using index-two current graphs and gave a separate index-four construction for $n=12$~\cite[Appendix~A, Figure~23]{Sun}.

We confirm this conjecture.

\begin{theorem}\label{thm:main}
For every integer \(n\geq3\),
\[
 \ga(K_n-C_n)=\ceil{\frac{n^2-9n+12}{12}},
\]
with precisely two exceptions, \(\ga(K_7-C_7)=1\) and \(\ga(K_{10}-C_{10})=3\).

\end{theorem}

For seven of the ten remaining residue classes, we begin with a triangular embedding on $n-1$ vertices. Suppose, for instance, that $n=12s+5$ with $s\geq2$. The Map Color Theorem already gives us a triangular embedding of $K_{12s+4}$. We require, however, such an embedding in which every three consecutive vertices in the sequence $0,1,\ldots,12s+1$ bound a face. These $12s$ faces form a strip of triangles into which we can insert the remaining vertex without increasing the genus (see \sect{sec:strip}). We give the constructions for all seven cases in Sections~\mbox{\ref{sec:graphs}--\ref{sec:three}}.

For the remaining three residue classes, $n\equiv2,10,11\pmod{12}$, we begin with triangular embeddings on all $n$ vertices and adapt an argument of Sun. In determining the genus of $K_n-C_5$, Sun~\cite[Lemmas~4.5 and~4.6]{SunCritical} constructs triangular embeddings in which the edges missing from $K_n$ form a path of length four. Deleting the edge joining the endpoints of this path then gives an embedding of $K_n-C_5$. To obtain an embedding of $K_n-C_n$ in the same way, we require the path to be Hamiltonian. In \sect{sec:short} we use flips to obtain such a path in the complement and then delete the edge joining its~endpoints.

Following Ringel and Youngs~\cite{Ringel}, we use current graphs to construct the initial embeddings. In his work on the genus of $K_n-K_2$, Jungerman~\cite{Jungerman} used what Sun~\cite[Sections~3 and~6.3]{Sun} calls \emph{Jungerman ladders}. We use the same modification of these ladders in all ten cases. The currents on the rails and rungs are given along with all other parameters in \journalref{Table}{tab:ladders}. We describe the ladder in \sect{sec:ladder}, and then need only show how to complete each current graph outside the ladder.

Finally, in \journalref{Proposition}{prop:onehandle} we show that
if $n\geq11$ and $F$ is a $2$-factor of $K_n$ consisting of
$k$ cycles, then $L(n)\leq\ga(K_n-F)\leq L(n)+k-1$.

\begingroup\linespread{0.96}\selectfont\compactdisplays[5pt]
\section{Preliminaries}\label{sec:preliminaries}

When possible, we follow the terminology of \emph{Graphs on Surfaces} by
Mohar and Thomassen~\cite{MT}. Graphs are finite,
simple, and undirected, unless stated otherwise.

Given an embedding of a graph $G$ in a surface $S$, we call
the components of $S\setminus G$ the \emph{faces} of the embedding.
An embedding is \emph{cellular}, or a \emph{2-cell embedding},
if each face is homeomorphic to an open disk.
Every minimum-genus embedding of a connected graph is
cellular~\cite[Proposition~3.4.1]{MT}. In a cellular embedding, the closed walk tracing the boundary of a
face is its \emph{facial walk}. We call the embedding a \emph{triangular
embedding}, or a \emph{triangulation}, if every facial walk has length three.

Let $G$ be a connected graph with at least one edge. A
\emph{rotation system} of $G$ is a collection
$\Pi=\{\pi_v\mid v\in V(G)\}$, where $\pi_v$ is a cyclic
permutation of the edges incident with $v$, called the
\emph{local rotation} at $v$. Given an embedding of $G$ in
an oriented surface, we take $\pi_v(e)$ to be the successor
of $e$ in clockwise order about $v$.

By the Heffter--Edmonds--Ringel rotation principle
\cite[pp.~\mbox{87--90}]{MT}, every rotation system of $G$
determines a cellular embedding of $G$ in an orientable surface,
unique up to a homeomorphism inducing the identity on $G$.

Each edge $\{u,v\}$ has two \emph{darts}, $u\to v$ and
$v\to u$, each the reverse of the other. For simple graphs
we write $\pi_v$ as a cyclic permutation of the neighbors of
$v$. In~tracing~a~facial~walk, the dart $u\to v$ is followed
by $v\to\pi_v(u)$. Each dart occurs precisely once among the
facial walks, which we consider up to cyclic shift.

We denote a triangular face by $\{u,v,w\}$, or by $(u,v,w)$
when specifying its orientation. In particular, $(u,v,w)$
gives $\pi_v(u)=w$, $\pi_w(v)=u$ and $\pi_u(w)=v$.

\subsection{Current graphs}\label{sec:current}

We denote by $\Z_M$ the additive group of integers modulo $M$.
A \emph{current graph} consists of an embedded graph together
with an assignment of a group element, called a \emph{current},
to each dart. Throughout we use currents in
$\Z_M$ and require that if a dart has current $\alpha$, its
reverse has current $-\alpha$.

We allow parallel edges in our current graphs, which we
distinguish in the local rotation at each end. A
\emph{half-edge} is a dart which is its own reverse. Half-edges are counted only once in both the local rotation and the degree of its incident vertex.

The facial walks of a current graph are called its
\emph{circuits} and their number its \emph{index}. The cyclic
sequence of currents obtained in tracing a circuit is its
\emph{log}. A vertex satisfies \emph{Kirchhoff's current law}
if its outgoing currents sum to zero.

We use the logs of a current graph to obtain a rotation
system for another graph. We call the resulting embedding
the \emph{derived embedding}. Suppose, for instance, that
we wish to embed $K_M$, where $M$ is even, using a current
graph of index two. We label the vertices of $K_M$ by the
elements of $\Z_M$ and write the two logs in rows $[0]$ and
$[1]$. To obtain the rotation at $i$, we add $i$ to each
entry in row $[0]$ if $i$ is even and in row $[1]$ if $i$ is
odd. Since $i$ is adjacent to every other vertex of $K_M$,
each nonzero element of $\Z_M$ must occur precisely once in
each row.

More generally, we take $d\mid M$ and number the $d$ circuits
from $0$ to $d-1$. For $i\equiv p\pmod d$, we obtain the
rotation at $i$ by adding $i$ to each entry in row $[p]$,
the log of circuit $p$. Thus, if we read $\alpha,\beta$
consecutively in this row, we have $i+\alpha,i+\beta$
consecutively in the rotation at $i$. In \sect{sec:jointgraphs}
we also use the letters $u,v,w$ for additional vertices.
We leave these entries fixed when adding $i$ to a row.

\subsection{Drawing conventions}\label{sec:conventions}

We read the currents in the direction of the arrows. We use a subscript such as $\alpha_{[p]}$ if we read $\alpha$ while tracing circuit $p$. The reverse dart then carries $(-\alpha)_{[p+\alpha]}$, taking subscripts modulo $d$. We represent a half-edge by the symbol $\dashv$.

We denote the vertices of our current graphs by bold numbers or letters. A subscript indicates which row contains the first outgoing current we list at a vertex. For instance, at $\mathbf{1}_0$ in \journalref{Fig.}{figure:five} this current belongs to row $[0]$.

When tracing a circuit, we read clockwise at solid vertices and
counterclockwise at hollow ones. Thus, upon entering a vertex
along a dart, we continue along the dart immediately following
its reverse in this order.

The boxes $U_i$ and $L_i$ represent the upper and lower rails
of ladder $i$, respectively, as in \sect{sec:ladder}. For $d=1$
we omit the subscript $i$. When the same label appears in two
boxes, these mark the two ends of the same rail. We also use
boxes to indicate where an edge continues elsewhere in the
drawing. An arrow entering a box labelled $\alpha_{[p]}$
continues from the box bearing the same current and subscript.
Together the two arrows represent a single edge. In both
conventions we take subscripts modulo $d$.

We draw the walk corresponding to our strip of triangles
with thick purple edges. When we give separate drawings for even and odd $s$,
we indicate in red what changes from one drawing to the other.

\Needspace{10\baselineskip}
\section{Inserting a vertex into a strip of triangles}\label{sec:strip}

We first consider $n\geq6$ with $n\equiv1,4,5,8\pmod{12}$. By~\eqref{eq:lower}, it suffices to embed $K_n-C_n$ on a surface of
genus $L(n)$. Notice that in these four cases
\[
                     n-1\equiv0,3,4,7\pmod{12},
\]
which, by the Map Color Theorem~\cite{Ringel,RingelYoungs}, are precisely
the residues for which $K_{n-1}$ admits a triangular embedding.
Furthermore, the genus of such an embedding is
\[
\begin{aligned}
 \ga(K_{n-1})
    &=\frac{(n-4)(n-5)}{12}=\frac{n^2-9n+20}{12}\\[4pt]
    &=\frac{n^2-9n+12}{12}+\frac23
      =\ceil{\frac{n^2-9n+12}{12}}=L(n).
\end{aligned}
\]
Thus there exists a triangular embedding of $K_{n-1}$ on precisely
the surface on which we wish to embed $K_n-C_n$.

\Needspace{8\baselineskip}
Suppose that, without increasing the genus, we can delete from this
embedding the edges of a Hamiltonian path
\[
                     P=(v_1,v_2,\ldots,v_{n-1})
\]
and insert a new vertex $x$ adjacent to every original vertex except
the endpoints of $P$. Then the only edges of $K_n$ that are missing from the resulting graph are those of $P$ and the two edges $\{x,v_1\}$ and $\{x,v_{n-1}\}$, which form the Hamiltonian cycle
\[
                     (x,v_1,v_2,\ldots,v_{n-1},x).
\]

We do not need to delete all the edges of $P$ before inserting $x$. It is also sufficient to delete only some subset of $P$'s edges if deleting them leaves a face $F$ with all $n-3$ internal vertices of $P$ on its boundary. We may then place $x$
inside $F$, join it to each of these vertices and delete the remaining
edges of $P$.

Suppose that every three consecutive
internal vertices of $P$ bound a triangular face. We thus have the
$n-5$ faces
\[
         \{v_i,v_{i+1},v_{i+2}\},\qquad 2\leq i\leq n-4.
\]
We call such an arrangement a \emph{strip of triangles}. More generally,
a strip through $t\geq3$ distinct vertices in a given order consists of
a triangular face for each of the $t-2$ consecutive triples of these vertices. \journalref{Fig.}{figure:strip} illustrates a strip of triangles~for $n=13$.

The interior edges of our strip are precisely
$\{v_i,v_{i+1}\}$ for $3\leq i\leq n-4$, all of which belong
to $P$. Thus, deleting these $n-6$ edges gives our desired
face $F$. After inserting $x$, it remains to delete the
four edges
\[
    \{v_1,v_2\},\qquad \{v_2,v_3\},\qquad
    \{v_{n-3},v_{n-2}\},\qquad \{v_{n-2},v_{n-1}\}.
\]

\stripcomparison

Thus, in each of these four cases, \emph{it suffices to construct a
triangular embedding of $K_{n-1}$ containing a strip of triangles
through $n-3$ distinct vertices}.

We need not, however, begin with a triangular embedding of the
complete graph. Suppose, for instance, that we begin with a
triangular embedding of $K_{n-1}$ with $\{v_1,v_2\}$ missing
and containing the same strip through $v_2,\ldots,v_{n-2}$.
Since $v_1$ lies outside the strip, we may obtain $F$ and
introduce $x$ just as before, leaving only three edges of $P$
to delete.

The argument for introducing $x$ applies
regardless of $n$ modulo $12$, as long as we have a triangular
embedding satisfying the hypotheses of the following lemma.

\begin{lemma}\label{lem:strip}
Let $n\geq6$. Suppose that a triangular embedding of a spanning
subgraph $G$ of $K_{n-1}$ contains a strip of triangles through
$n-3$ distinct vertices. Let $P$ be a Hamiltonian path in
$K_{n-1}$ joining the two vertices outside the strip. If $P$
contains every interior edge of the strip and every edge of
$K_{n-1}$ missing from $G$, then $K_n-C_n$ embeds on the same
surface.
\end{lemma}
\begin{proof}
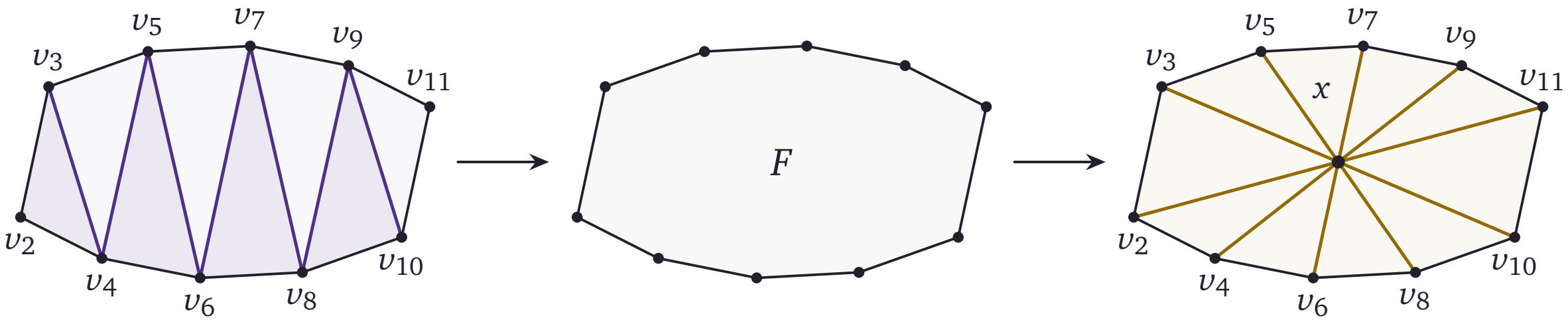
Delete the interior edges of the strip, all of which belong to $P$.
Insert a vertex $x$ in the resulting face and attach it to each of
the $n-3$ vertices on its boundary by a new edge. As \journalref{Fig.}{figure:strip} demonstrates, this gives a new
triangulation on the same surface, now on $n$ vertices.

The edges originally missing from $G$, along with those we have
just deleted, all belong to $P$. Further, $x$ is adjacent to
every vertex of $P$ except its two endpoints.

Of the $n-2$ edges of $P$, we have just deleted $n-6$.
We now delete whichever of the other four edges were
present in $G$. The only edges of $K_n$ missing from the resulting graph
are then those of $P$ and the two edges joining $x$ to
the endpoints of $P$. Together these form a Hamiltonian
cycle, as desired.
\end{proof}

Suppose the triangular embedding of $G$ in \journalref{Lemma}{lem:strip}
has genus $L(n)$. After introducing $x$, we have a triangulation
on $n$ vertices of the same genus, and hence $3n-6+6L(n)$ edges
by Euler's formula. We denote by $k(n)$ the number of edges we still have to delete.
Since $K_n-C_n$ has $n(n-3)/2$ edges, we have
\begin{equation}\label{eq:excess}
    k(n)=3n-6+6L(n)-\frac{n(n-3)}2.
\end{equation}

Of the $n-2$ edges of $P$, we deleted $n-6$ in obtaining $F$
and have $k(n)$ left to delete. Since every edge of $K_{n-1}$
missing from $G$ belongs to $P$, there must have been $4-k(n)$ edges missing to begin with.

Since $k(n)$ depends only on $n$, we could just as well have
begun with a triangulation on all $n$ vertices of genus $L(n)$
and would still have $k(n)$ edges left to delete. Thus precisely
$n-k(n)$ edges of $K_n$ would have been missing to begin with. Conversely, by Euler's formula, either way the
corresponding triangulation has genus $L(n)$.

For instance, in the cases $n\equiv2,10,11\pmod{12}$ considered
in \sect{sec:short}, we have $k(n)=1$. If the $n-1$ missing
edges form a Hamiltonian path, we need only delete the edge
joining its endpoints.

More generally, the $n-k(n)$ missing edges must all belong to
a Hamiltonian cycle. Since $k(n)>0$ in all ten cases, deleting
$k(n)$ edges from such a cycle leaves precisely $k(n)$
vertex-disjoint paths covering all $n$ vertices, where we
count an isolated vertex as a path of length zero.

Conversely, suppose the missing edges form $k(n)$ such paths.
We may order these paths arbitrarily and delete from our graph the edge joining the last vertex of each path
to the first vertex of the next, finally joining the last
path back to the first. Thus, by deleting precisely $k(n)$
edges, we obtain a Hamiltonian cycle in the complement.

Thus, whether we begin with $n-1$ or $n$ vertices, \emph{it
suffices to construct a triangular embedding of a spanning
subgraph $H$ of $K_n$ whose complement consists of $k(n)$
vertex-disjoint paths covering all $n$ vertices}.

\begin{currenttable}
\begin{tabular*}{.96\linewidth}{@{\extracolsep{\fill}}cccl@{}}
\toprule
$n\bmod12$ & $k(n)$ & $4-k(n)$ & Edges missing from $K_{n-1}$\\
\midrule
$1,4,5,8$ & 4 & 0 & None\\
$3,6$     & 3 & 1 & $\{u,v\}$\\
$7$       & 1 & 3 & The edges of a triangle\\
\midrule
$n\bmod12$ & $k(n)$ & $n-k(n)$ & Edges missing from $K_n$\\
\midrule
$2,10$ & 1 & $n-1$ & $\{u,v\}$ and the edges of two disjoint cycles of equal length\\
$11$   & 1 & $n-1$ & $\{u,v\}$ and the edges of a single cycle\\
\bottomrule
\end{tabular*}
\end{currenttable}

A priori, it appears that we might handle the four cases
$n\equiv2,7,10,11\pmod{12}$ together, since
$k(n)=1$ in each case, we could seek a triangular embedding of
either $K_{n-1}$ with three edges missing or $K_n$ with $n-1$
edges missing.

We single out residue $7$ since, for $s\geq4$, we may use the
same strip of triangles for residues $4,6,7$. In each case we
begin with $K_{12s+3}$, adjoining for residues $6$ and $7$ two
and three vertices, respectively, each adjacent to precisely
the original vertices.

For residue $7$, however, the three missing edges form a triangle
and hence cannot all belong to $P$ as required by
\journalref{Lemma}{lem:strip}. In \sect{sec:near} we change which edges
are missing after introducing $x$ for residues $6$ and $7$.
For residue $3$ we do so before introducing $x$, as we
shall see in \sect{sec:three}.

For residues $2,10,11$ we begin with $K_{n-2}$ and adjoin two
nonadjacent vertices $u,v$, each adjacent to every original
vertex. Upon deleting from $K_{n-2}$ the $n-2$ edges indicated
in the table, the complement would already be a Hamiltonian path if it
were connected, although $\{u,v\}$ is its own component. In \sect{sec:short} we use flips to obtain a Hamiltonian
path in the complement.

\par\endgroup
\section{Strips of triangles in embeddings of complete graphs}
\label{sec:graphs}

We now construct triangular embeddings of $K_{n-1}$ containing
the strips of triangles required by \journalref{Lemma}{lem:strip}
for residues $5$, $1$ and $8$. We treat residue $4$ together
with residues $6$ and $7$ in \sect{sec:near}.

We begin with residue $5$, for which it suffices to prescribe
just two faces of the strip.

\subsection{Prescribing a strip of triangles}\label{sec:numeric}

Let $n=12s+5$, $s\geq2$, and label the vertices of $K_{12s+4}$
by the elements of $\Z_{12s+4}$. For our strip to follow the
order $0,1,\ldots,12s+1$, we require the following $12s$ faces
\[
\begin{aligned}
 &\{0,1,2\},\quad \{2,3,4\},\quad \{4,5,6\},\quad\ldots,\quad
       \{12s-2,12s-1,12s\},\\[5pt]
 &\{1,2,3\},\quad \{3,4,5\},\quad \{5,6,7\},\quad\ldots,\quad
       \{12s-1,12s,12s+1\}.
\end{aligned}
\]
In either list we obtain each successive triangle by adding
two to each vertex of the preceding triangle. We therefore
choose our rotations so that adding two to each entry in the
rotation at $i$ gives the rotation at $i+2$. Thus the rotations
at $0$ and $1$ determine those at all even and odd vertices,
respectively.

Taking $(0,1,2)$ as our first face, we have already used the
dart $1\to2$. Since each dart occurs precisely once among the
facial walks, our second face must use the dart $2\to1$,
giving $(1,3,2)$. The first four faces of our strip are
\begingroup\compactdisplays
\begin{equation}\label{eq:firstfour}
(0,1,2),\qquad (1,3,2),\qquad (2,3,4),\qquad (3,5,4).
\end{equation}
\endgroup
Since adding two preserves the facial walks, it suffices to
prescribe the first two of these faces.

\Needspace{10\baselineskip}
In the notation of \sect{sec:current}, the two faces require
$2,1,-1,-2$ consecutively in row $0$.
Let $w$ immediately follow $-2$ in this row. Since $-2,w$
occur consecutively in the rotation at $0$, we must have
the face $(-2,0,w)$. Thus $w,0$ occur consecutively in the
rotation at $-2$, giving $w+2,2$ in row $0$. Our row
therefore has the form
\[
    [0]{:}\enspace\ldots,w+2,2,1,-1,-2,w,\ldots .
\]
To preserve the symmetry of our original four entries, we must have
\[
    w+2\equiv-w\pmod{12s+4},\qquad\text{or equivalently}\qquad
    w\equiv-1\pmod{6s+2}.
\]
Of the two solutions $-1$ and $6s+1$, the first already occurs
in our row. Thus $w=6s+1$. We next consider the rotation at $w$. Here $0$ is immediately
followed by $-2$. Since $w$ is odd and
$-2-w\equiv w\pmod{12s+4}$, we also require $-w,w$
consecutively in row $1$.

Thus the single face $(-2,0,w)$ prescribes three
pairs of consecutive entries in our rows, one for each of its
vertices. We use a current graph to record these
requirements (see Sun~\cite[Section~2.1]{Sun}).

We associate a vertex of our current graph with each prescribed
face. Faces obtained from one another by adding the same even
integer to each vertex label correspond to the same vertex of
our current graph. The successive differences around a face give the outgoing
currents at the corresponding vertex in cyclic order.

For instance, in tracing the face $(-2,0,w)$ we obtain the
outgoing currents $2,w,w$. The first occurrence of $w$
corresponds to the dart $0\to w$ and the second to the dart
$w\to-2$. Thus one belongs to row $0$ and the other to
row $1$.

\Needspace{9\baselineskip}
For the three faces prescribed so far, we obtain the
following table.
\begin{currenttable}
\setlength{\tabcolsep}{5pt}
\renewcommand{\arraystretch}{1.08}
\begin{tabular*}{\linewidth}{@{\extracolsep{\fill}}cccl@{}}
\toprule
Vertex & Face & Outgoing currents & \multicolumn{1}{c@{}}{Prescribed entries}\\
\midrule
$\mathbf{1}_0$ & $(0,1,2)$ & $(1_{[0]},1_{[1]},(-2)_{[0]})$ &
$\begin{array}{@{}l@{}}
 {[0]}{:}\enspace \ldots,2,1,\ldots,-1,-2,\ldots\\
 {[1]}{:}\enspace \ldots,-1,1,\ldots
\end{array}$\\
\addlinespace[6pt]
$\mathbf{2}_1$ & $(1,3,2)$ & $(2_{[1]},(-1)_{[1]},(-1)_{[0]})$ &
$\begin{array}{@{}l@{}}
 {[0]}{:}\enspace \ldots,1,-1,\ldots\\
 {[1]}{:}\enspace \ldots,-2,-1,\ldots,1,2,\ldots
\end{array}$\\
\addlinespace[6pt]
$\mathbf{3}_0$ & $(-2,0,w)$ & $(2_{[0]},w_{[0]},w_{[1]})$ &
$\begin{array}{@{}l@{}}
 {[0]}{:}\enspace \ldots,-w,2,\ldots,-2,w,\ldots\\
 {[1]}{:}\enspace \ldots,-w,w,\ldots
\end{array}$\\
\bottomrule
\end{tabular*}
\end{currenttable}

We take the darts of our current graph corresponding to
$i\to i+\alpha$ and $i+\alpha\to i$ to be reverses of one
another. From the table we see that the dart carrying
$(-2)_{[0]}$ at $\mathbf{1}_0$ has its reverse at
$\mathbf{3}_0$, where it carries $2_{[0]}$. The reverses of
the darts carrying $1_{[0]}$ and $1_{[1]}$ at $\mathbf{1}_0$
carry $(-1)_{[1]}$ and $(-1)_{[0]}$, respectively. Both are
at $\mathbf{2}_1$, giving two parallel edges between
$\mathbf{1}_0$ and $\mathbf{2}_1$.

\Needspace{18\baselineskip}
In \journalref{Fig.}{figure:portion} we trace part of circuit
$0$ of \journalref{Fig.}{figure:five}(a) in blue. Suppose we enter
$\mathbf{3}_0$ from the reverse of the dart
carrying $w_{[1]}$. We thus read $(-w)_{[0]}$. Reading clockwise
at $\mathbf{3}_0$, we follow the dart carrying $2_{[0]}$ to
$\mathbf{1}_0$. Again reading clockwise, we traverse the upper
purple edge carrying $1_{[0]}$ to $\mathbf{2}_1$. Here we read
counterclockwise and return along the lower purple edge.
On this dart we read $(-1)_{[0]}$.
We return to $\mathbf{3}_0$ along the dart carrying $(-2)_{[0]}$
and leave along the dart carrying $w_{[0]}$. We have thus read
$-w,2,1,-1,-2,w$ consecutively in row $[0]$, precisely as
required. Adding $0,2$ and $4$ to these six entries gives the
portions of the rotations at $0,2$ and $4$ shown on the right.

\begin{center}
\refstepcounter{figure}\label{figure:portion}%
\begin{tikzpicture}[x=1mm,y=1mm,line cap=round,line join=round,
    font=\small,inner sep=0pt,outer sep=0pt,text=ink,
    along/.style={postaction={decorate},decoration={markings,
      mark=at position #1 with {\arrow{Stealth[length=2.2mm,width=1.8mm]}}}},
    side/.style={draw=ink,line width=.65pt,along=.5},
    walk/.style={stripwalk,along=.47},
    turn/.style={draw=midblue,line width=1pt,along=#1},
    logentry/.style={text=midblue,font=\small\boldmath},
    dot/.style={circle,minimum size=3.4mm,line width=.75pt}]
  \node[anchor=base,font=\bfseries] at (37,22.3) {Current graph};
  \node[anchor=base,font=\bfseries] at (124.5,22.3)
    {Rotations at even vertices of \(K_{12s+4}\)};
  
  \draw[side] (14,0)--(4,-15);
  \draw[side] (14,0)--(24,-15);
  \node at (9.75,-13.8) {$w_{[1]}$};
  \node at (18.25,-13.8) {$w_{[0]}$};
  \draw[draw=ink,line width=.65pt,along=.325] (14,0)--(36,0);
  \node at (25,2.8) {$2_{[0]}$};
  \draw[walk] (36,0).. controls (41,12) and (56.5,12) ..(61.5,0);
  \draw[walk] (36,0).. controls (41,-12) and (56.5,-12) ..(61.5,0);
  \node[text=violetink] at (48.75,5.35) {$1_{[0]}$};
  \node[text=violetink] at (48.75,-5.35) {$1_{[1]}$};
  \draw[side] (61.5,0)--(75,0);
  \node at (68.25,3.2) {$2_{[1]}$};
  \node[dot,draw=black,fill=black] at (14,0) {};
  \node[dot,draw=violetink,fill=violetink] at (36,0) {};
  \node[dot,draw=violetink,fill=white] at (61.5,0) {};
  \node at (13.3,9.8) {$\mathbf{3}_0$};
  \node[text=violetink] at (35,-8.7) {$\mathbf{1}_0$};
  \node[text=violetink] at (65,-6.1) {$\mathbf{2}_1$};

  \draw[white,line width=2.6pt] (48.75,13)
    .. controls (55.3,13) and (57,7.4) .. (57,0)
    .. controls (57,-7.4) and (55.3,-13) .. (48.75,-13);
  \draw[turn=.44] (.8,-13) -- (11,2.3) .. controls (12.2,4.1) and (13,5.7) .. (16.5,5.7);
  \draw[turn=.82] (16.5,5.7) -- (32,5.7);
  \draw[turn=.60] (32,5.7) .. controls (37,5.7) and (38,13) .. (48.75,13)
    .. controls (55.3,13) and (57,7.4) .. (57,0);
  \draw[turn=.40] (57,0) .. controls (57,-7.4) and (55.3,-13) .. (48.75,-13)
    .. controls (38,-13) and (37,-3.8) .. (32,-3.8);
  \draw[turn=.40] (32,-3.8) -- (21.7,-3.8);
  \draw[turn=.60] (21.7,-3.8) arc[start angle=90,end angle=213.69,radius=1.2]
    -- (26.3,-14.08);
  \node[logentry] at (3.25,-1.95) {$-w$};
  \node[logentry] at (27.7,9.1) {$2$};
  \node[logentry] at (49.8,16.4) {$1$};
  \node[logentry] at (49.8,-16.4) {$-1$};
  \node[logentry] at (27.3,-7.5) {$-2$};
  \node[logentry] at (28.7,-12.4) {$w$};
  \node at (124.5,-.6) {%
    \renewcommand{\arraystretch}{1.54}%
    \setlength{\tabcolsep}{0pt}%
    \begin{tabular*}{89mm}{@{\extracolsep{\fill}}lcccccccc@{}}
      \color{midblue}Log of circuit \(0\) &
      \color{midblue}\(\ldots\)& \color{midblue}\(-w\)& \color{midblue}\(2\)&
      \color{midblue}\(1\)& \color{midblue}\(-1\)& \color{midblue}\(-2\)&
      \color{midblue}\(w\)& \color{midblue}\(\ldots\)\\
      \midrule
      Rotation at \(0\)& \(\ldots\)& \(-w\)& \(2\)& \(1\)& \(-1\)& \(-2\)& \(w\)& \(\ldots\)\\
      Rotation at \(2\)& \(\ldots\)& \(2-w\)& \(4\)& \(3\)& \(1\)& \(0\)& \(2+w\)& \(\ldots\)\\
      Rotation at \(4\)& \(\ldots\)& \(4-w\)& \(6\)& \(5\)& \(3\)& \(2\)& \(4+w\)& \(\ldots\)
    \end{tabular*}};
\end{tikzpicture}\par\smallskip
\footnotesize\textbf{Fig.~\thefigure.}\enspace Part of circuit \(0\)
and the corresponding entries in the rotations at \(0\), \(2\) and \(4\).
\end{center}

Returning to our strip through $0,1,\ldots,12s+1$, recall
from~\eqref{eq:firstfour} that the second face shares the edge
$\{1,2\}$ with the first and $\{2,3\}$ with the third.
In tracing the second face $(1,3,2)$, these give the two
occurrences of $-1$ at $\mathbf{2}_1$, one in each row.
Thus, in following our strip, we alternate between the two
parallel edges joining $\mathbf{1}_0$ and $\mathbf{2}_1$,
shown in purple in \journalref{Fig.}{figure:five}.

For $n=12s+5$ we used two rows and prescribed the first two
faces of our strip. For $n=12s+8$ we shall use only one row
but prescribe the first twelve faces.

Let $M=n-1$ and suppose we use $d$ rows, where $d\mid M$
(see \sect{sec:current} and Youngs~\cite[p.~181]{YoungsThree}
for $d=3$). Since vertices whose labels differ by a multiple
of $d$ use the same row, adding any multiple of $d$ to the
vertex labels preserves the rotations and hence the facial walks.

Let $w_0,w_1,\ldots$ be the vertices of our strip in order.
We choose a positive even integer $\ell$ and a multiple
$h$ of $d$ such that
\begin{equation}\label{eq:block}
                  w_{i+\ell}=w_i+h
\end{equation}
whenever both indices occur. Thus we obtain each face of
our strip after the first $\ell$ simply by adding $h$ to
each vertex of the face $\ell$ places earlier. We take
$\ell$ even since the orientations of the faces alternate
along our strip. In particular, it suffices to prescribe
the first $\ell$ faces.

We obtain the $(\ell+1)$st face from the first by adding
$h$ to each vertex. Since neither the successive differences
nor their subscripts change, these two faces correspond to
the same vertex of our current graph. Thus, in following
our strip, we trace a closed walk of length $\ell$.

\Needspace{21\baselineskip}
\subsection{The ladder construction}\label{sec:ladder}

We now wish to construct a current graph of index $d$
whose logs give our $d$ rows of differences. We recall
the following sufficient conditions for these rows to
give a triangular embedding of $K_M$ (see
Sun~\cite[Section~2.1]{Sun} and~\cite[Section~3]{SunCritical}).

\begin{lemma}\label{lem:numerical}
Let \(d\mid M\), where \(M\geq3\). Suppose we have a current graph
with currents in \(\Z_M\) and subscripts taken modulo \(d\), satisfying
the following conditions.
\begin{enumerate}[label=\upshape(\roman*)]
\item If a dart carries \(\alpha_{[p]}\), its reverse carries
      \((-\alpha)_{[p+\alpha]}\).
\item At each vertex the outgoing currents in cyclic order are
      \(\alpha_{[p]},\beta_{[p+\alpha]},\gamma_{[p+\alpha+\beta]}\),
      where \(\alpha+\beta+\gamma=0\) in \(\Z_M\).
\item For each \(p\), the darts with subscript \(p\) form a single
      circuit \(p\) whose log is a cyclic permutation of the nonzero
      elements of \(\Z_M\).
\end{enumerate}
Taking the log of each circuit \(p\) as row \(p\), we obtain a
triangular embedding of \(K_M\). The currents in (ii) give the face
\((i,i+\alpha,i+\alpha+\beta)\) for each \(i\equiv p\pmod d\).
Doing this for each vertex of our current graph gives us all of
the faces of our embedding of \(K_M\).
\end{lemma}

\begin{proof}
By (iii), adding \(i\) to row \(p\), where \(i\equiv p\pmod d\),
gives a cyclic permutation of all vertices of \(K_M\) other
than \(i\). We take this as the rotation at \(i\).

At a vertex as in (ii), if we enter along the reverse of the
dart carrying \(\alpha_{[p]}\), we leave along the dart carrying
\(\beta_{[p+\alpha]}\). Thus by (i) we read \(-\alpha,\beta\)
consecutively in row \(p+\alpha\). Adding \(i+\alpha\), we see
that \(i\) is immediately followed by \(i+\alpha+\beta\) in
the rotation at \(i+\alpha\). Applying the same argument to
\(\beta,\gamma\) and \(\gamma,\alpha\), we continue to
\(i+\alpha+\beta+\gamma=i\) and then to \(i+\alpha\).
Thus \((i,i+\alpha,i+\alpha+\beta)\) is a facial walk.

By (iii) each dart \(i\to i+\alpha\) of \(K_M\) corresponds
to precisely one dart carrying \(\alpha_{[p]}\). Taking this
dart first in (ii) gives the face containing \(i\to i+\alpha\).
\end{proof}

\Needspace{5\baselineskip}
In all ten cases we use the following modification of a Jungerman
ladder. We begin with $d$ ladders, numbered from $0$ to $d-1$.
Each consists of two horizontal paths, an upper and a lower
\emph{rail}, joined by $m$ edges called \emph{rungs}. We number
the columns of rungs from $1$ to $m$ from left to right.

Write $\mathbf{U}_{i,j},\mathbf{L}_{i,j}$ for the vertices in
column $j$ on the upper and lower rails of ladder $i$, omitting
$i$ when $d=1$. We leave the rungs in odd columns unchanged.
In even columns we move the lower end of each rung from
$\mathbf{L}_{i,j}$ to $\mathbf{L}_{i-1,j}$, taking $i$ modulo $d$.
For $d=2$ this interchanges the two lower ends.

\begin{figure}[!b]
\centering
\refstepcounter{figure}\label{figure:ladder}%
\pdfbookmark[3]{Figure \thefigure. The ladders}{diagram-ladder}%
\begingroup
\definecolor{ink}{HTML}{19171D}
\begin{tikzpicture}[x=1mm,y=-1mm,line cap=round,line join=round,
    font=\small,text=ink,inner sep=0pt,outer sep=0pt,
    flow/.style={postaction={decorate},decoration={markings,
      mark=at position #1 with {\arrow{Stealth[length=2.25mm,width=2.08mm,inset=.32mm]}}}},
    edge/.style={draw=ink,line width=.6pt},
    dot/.style={circle,draw=ink,fill=#1,minimum size=3.25mm,line width=.64pt},
    current/.style={font=\fontsize{9.6}{10.8}\selectfont},
    rail/.style={draw=ink,line width=.55pt,fill=white,minimum height=6mm,minimum width=9mm}]
  \def\start{17}\def\first{37}\def\second{63}\def\third{110}\def\fourth{136}
  \def\endx{162}\def\mid{89}\def\gap{12}\def\step{26}
  \pgfmathsetmacro{\lastrow}{2*\step+\gap}
  
  \foreach \i in {0,1,2}\foreach \dy in {0,\gap}{
    \pgfmathsetmacro{\y}{\i*\step+\dy}
    \draw[edge,flow=.53] (\start,\y)--(\first,\y);
    \draw[edge,flow=.5] (\first,\y)--(\second,\y);
    \draw[edge,flow=.77] (\second,\y)--({\mid-6},\y);
    \node at (\mid,\y) {$\cdots$};
    \draw[edge] ({\mid+6},\y)--(\third,\y);
    \draw[edge,flow=.5] (\third,\y)--(\fourth,\y);
    \draw[edge,flow=.66] (\fourth,\y)--(\endx,\y);}

  \foreach \x/\j in {\first/1,\third/{m-1}}{
    \foreach \i in {0,1,2}{
      \pgfmathsetmacro{\y}{\i*\step}
      \draw[edge,flow=.5] (\x,\y)--(\x,{\y+\gap});
      \node[dot=white] at (\x,\y) {};
      \node[dot=ink] at (\x,{\y+\gap}) {};
      \node[current,anchor=east] at ({\x-1.9},{\y+\gap/2}) {$r_{\j}$};
    }}

  \foreach \x/\j in {\second/2,\fourth/m}{
    \foreach \i in {1,2}{
      \pgfmathsetmacro{\y}{\i*\step}
      \draw[edge,flow=.5] (\x,\y)--(\x,{\y-\step+\gap});
      \node[dot=ink] at (\x,\y) {};
      \node[dot=white] at (\x,{\y-\step+\gap}) {};
      \node[current,anchor=east] at ({\x-1.9},{\y-(\step-\gap)/2}) {$r_{\j}$};
    }
    \draw[edge,flow=.5,preaction={draw=white,line width=4pt},rounded corners=1.8mm]
      (\x,0)--({\x+6},6)--({\x+6},{\lastrow-6})--(\x,\lastrow);
    \node[current,anchor=west] at ({\x+7.9},{\lastrow/2}) {$r_{\j}$};
    \node[dot=white] at (\x,0) {};
    \node[dot=ink] at (\x,\lastrow) {};
  }

  \foreach \x/\j in {{(\start+\first)/2}/0,{(\first+\second)/2}/1,
      {\second+.74*(\mid-6-\second)}/2,{(\third+\fourth)/2}/{m-1},{\fourth+.65*(\endx-\fourth)}/m}{
    \node[current] at ({\x},-3.3) {$u_{\j}$};
    \node[current] at ({\x},{\gap+3.3}) {$\ell_{\j}$};}
  \foreach \i in {0,1,2}{
    \node[rail] at (7,{\i*\step}) {$U_{\i}$};
    \node[rail] at (7,{\i*\step+\gap}) {$L_{\i}$};}
  \foreach \x/\j/\kind in {\first/1/odd,\second/2/even,\third/{m-1}/odd,\fourth/m/even}
    \node at (\x,-9.7) {$j=\j$ \textup{(\kind)}};
\end{tikzpicture}\par
\endgroup
\vspace{1.9mm}
\begin{minipage}{\linewidth}\footnotesize
\textbf{Fig.~\thefigure.}\enspace The ladders for \(d=3\) and even \(m\).
The long rung in column \(2\) joins \(\mathbf U_{0,2}\) to \(\mathbf L_{2,2}\).
\end{minipage}
\end{figure}

\begingroup\compactdisplays[5pt]
We direct the rails from left to right and the rungs from the
upper rails to the lower rails. As in \journalref{Fig.}{figure:ladder},
let $r_j$ be the current on each rung in column $j$ and $u_j,\ell_j$
the currents leaving this column on the upper and lower rails,
respectively. We denote the currents entering from the left by
$u_0,\ell_0$.

At either end of a rung we take
the cyclic order $(\text{left},\text{rung},\text{right})$.
Thus, omitting subscripts, the outgoing currents are
\[
\begin{array}{r@{\qquad}l}
\mathbf{U}_{i,j}&(-u_{j-1},r_j,u_j),\\
\mathbf{L}_{i,j}&(-\ell_{j-1},-r_j,\ell_j).
\end{array}
\]
The integer $c$ in \journalref{Table}{tab:ladders} determines the rung
currents. Given $u_0,\ell_0$, Kirchhoff's current law then
determines the remaining currents on the rails.
\begin{equation}\label{eq:ladder}
r_j=(-1)^j(c-j),\qquad u_j=u_{j-1}-r_j,\qquad \ell_j=\ell_{j-1}+r_j.
\end{equation}

\Needspace{6\baselineskip}
It remains to determine the subscripts. If the leftward dart at
$\mathbf{U}_{i,j}$ has subscript $p$, the rightward dart has
subscript $p-u_j$ and its reverse again has subscript $p$.
The same holds on the lower rails. Thus the leftward darts along
each rail have a common subscript, say $p_i$ on upper rail $i$
and $q_i$ on lower rail $i$. We number the lower rails so that $q_i=i$.

To determine $p_i$, consider the dart from $\mathbf{U}_{i,1}$ to
$\mathbf{L}_{i,1}$ in the first column. Since $r_1$ follows $-u_0$,
this dart has subscript $p_i-u_0$. Its reverse has subscript
$i-\ell_0$ since $-r_1$ follows $-\ell_0$ at $\mathbf{L}_{i,1}$.
Thus by (i) of \journalref{Lemma}{lem:numerical} we require
$p_i-u_0+r_1\equiv i-\ell_0\pmod d$. Since $r_1=1-c$, we take
$p_i\equiv i+c-1-\ell_0+u_0\pmod d$. We use the same formula when $m=0$.

We now verify that this choice of $p_i$ gives the required
rungs in the remaining columns. Fix $i$ and suppose we join
$\mathbf{U}_{i,j}$ to $\mathbf{L}_{k_j,j}$. As above, we require
$p_i-u_{j-1}+r_j\equiv k_j-\ell_{j-1}\pmod d$, or equivalently
$k_j\equiv p_i-u_j+\ell_{j-1}\pmod d$. Thus by~\eqref{eq:ladder},
for $1\leq j<m$,
\[
 k_{j+1}-k_j\equiv (u_j-u_{j+1})+(\ell_j-\ell_{j-1})
 =r_{j+1}+r_j=(-1)^j\pmod d.
\]
Since $k_1=i$, we obtain $k_j=i$ in odd columns and $k_j=i-1$
in even columns, as desired.

To determine which vertices outside the ladder are joined to the
ends of upper rail \(i\), we look for the outgoing current
\((u_0)_{[p_i-u_0]}\) at the left end and \((-u_m)_{[p_i]}\) at
the right. For lower rail \(i\) the corresponding currents are
\((\ell_0)_{[q_i-\ell_0]}\) and \((-\ell_m)_{[q_i]}\), respectively.
When \(m=0\), the two currents for each rail correspond to the two
directions of a single edge.

For each residue the ladder accounts for all but a fixed number of currents in each row.

\begin{currenttable}
\renewcommand{\arraystretch}{0.94}
\refstepcounter{table}\label{tab:ladders}%
\pdfbookmark[3]{Table \thetable. Ladder parameters}{table-ladders}
\textbf{Table~\thetable.}\enspace Ladder parameters for \(n=12s+r\).\par\smallskip
\setlength{\tabcolsep}{3pt}
\begin{tabular*}{\linewidth}{@{\extracolsep{\fill}}cccccccc@{}}
\toprule
\(r\)& Range & \(M\)&\(d\)& \(m\)& \(c\)& \(u_0\)& \(\ell_0\)\\
\midrule
\(5\) & \(s\geq2\) & \(12s+4\) & \(2\) & \(2s-4\) & \(2s-1\) & \(2s+2\) & \(6s+1\)\\
\(1\) & \(s\geq3\) & \(12s\) & \(4\) & \(2s-6\) & \(2s-3\) & \(2s+2\) & \(6s-2\)\\
\(8\) & \(s\geq7\) & \(12s+7\) & \(1\) & \(2s-14\) & \(2s-9\) & \(2s+7\) & \(6s-2\)\\
\midrule
\(4,6,7\)&\(s\geq4\)&\(12s+3\)&\(3\)&\(2s-8\)&\(2s\)&\(2s+1\)&\(6s\)\\
\(2,3\)&\(s\geq4\)&\(12s\)&\(4\)&\(2s-8\)&\(2s-4\)&\(2s+1\)&\(6s-1\)\\
\(10\)&\(s\geq3\)&\(12s+8\)&\(4\)&\(2s-5\)&\(2s-2\)&\(2s+3\)&\(-4s-5\)\\
\(11\)&\(s\geq4\)&\(12s+9\)&\(3\)&\(2s-7\)&\(2s-2\)&\(2s+4\)&\(6s+2\)\\
\bottomrule
\end{tabular*}
\end{currenttable}

We now trace the circuits through the ladder in all ten cases.
By (i) and (ii) of \journalref{Lemma}{lem:numerical}, on reaching a vertex
of the ladder along a dart carrying \(\alpha_{[p]}\), we continue
along a dart with subscript \(p+\alpha-\alpha=p\).

For each subscript \(p\), the darts along which we enter the ladder carry
\begin{equation}\label{eq:ends}
 u_0,\ \ell_0\quad\text{from the left},\qquad
 -u_m,\ -\ell_m\quad\text{from the right}.
\end{equation}
We write \(a\mapsto b\) if we enter the ladder along the dart
carrying \(a\) and leave along the dart carrying \(b\).

\Needspace{18\baselineskip}
\begin{lemma}\label{lem:ladder}
With the parameters of \journalref{Table}{tab:ladders}, fix a
subscript \(p\). In tracing a circuit of the current graph,
suppose we enter the ladder from the left along a dart carrying
\(u_0\) or \(\ell_0\). We then traverse one rung in each column,
alternating between upper and lower rails until we leave the
ladder on the right. Thus, for even \(m\) we have
\begin{equation}\label{eq:passages}
 u_0\mapsto u_m,\qquad \ell_0\mapsto\ell_m,
\end{equation}
whereas for odd \(m\) we have
\[
 u_0\mapsto\ell_m,\qquad \ell_0\mapsto u_m.
\]
If instead we enter the ladder from the right, we remain on
the same rail regardless of the parity of \(m\). Thus
\[
 -u_m\mapsto-u_0,\qquad -\ell_m\mapsto-\ell_0.
\]

In this way we follow each of the \(6m+4\) darts of subscript
\(p\) on the rails and rungs precisely once. The currents we traverse are distinct and nonzero modulo \(M\) and are precisely
the integers in the following five intervals and their
negatives. We take \([a,b]\) to be empty whenever \(b<a\).
\begin{currenttable}\footnotesize\upshape\renewcommand{\arraystretch}{1.06}
\begin{tabular}{@{}lll@{}}
\toprule
Edges & Current & Interval\\
\midrule
Rungs & \(|r_j|=c-j,\quad 1\leq j\leq m\) & \([c-m,c-1]\)\\
Upper rail & \(u_{2i}=u_0+i\) & \([u_0,u_0+\lfloor m/2\rfloor]\)\\
 & \(u_{2i+1}=u_0+c-1-i\) & \([u_0+c-\lceil m/2\rceil,u_0+c-1]\)\\
Lower rail & \(\ell_{2i+1}=\ell_0-c+1+i\) & \([\ell_0-c+1,\ell_0-c+\lceil m/2\rceil]\)\\
 & \(\ell_{2i}=\ell_0-i\) & \([\ell_0-\lfloor m/2\rfloor,\ell_0]\)\\
\bottomrule
\end{tabular}
\end{currenttable}
\end{lemma}
\endgroup

\begin{proof}
Fix a column \(j\). At \(\mathbf U_{i,j}\) the current \(r_j\)
follows \(-u_{j-1}\) and so has subscript \(p_i-u_{j-1}\).
As \(i\) varies, \(p_i\) runs through all \(d\) subscripts and
hence so does \(p_i-u_{j-1}\). The same holds for each of the
other five outgoing currents. Thus precisely six darts of
subscript \(p\) begin in each column.

Since the cyclic order is \((\text{left},\text{rung},\text{right})\),
on entering from the left we cross a rung in each of the \(m\)
columns. Thus we enter column \(j\) once on an upper rail and
once on a lower rail, giving \(r_j,-r_j,u_j,\ell_j\).
From the right we stay on the same rail, giving
\(-u_{j-1},-\ell_{j-1}\). Together with the four darts
in~\eqref{eq:ends} this accounts for each of the \(6m+4\)
darts precisely once, even when \(m=0\).

By~\eqref{eq:ladder}, \(u_{j+2}-u_j=\ell_j-\ell_{j+2}
=-r_{j+1}-r_{j+2}=(-1)^j\). Thus alternate currents on each
rail are consecutive integers, giving the five intervals above.
The two for each rail are disjoint since \(c>m\). Substituting from \journalref{Table}{tab:ladders}, we see
that the integers in these five intervals have distinct
absolute values strictly between \(0\) and \(M/2\).
\end{proof}

In particular, no circuit lies entirely within the ladder.
If \(a\mapsto b\) in row \(p\),
we leave the ladder along the dart carrying \(b_{[p]}\).
The next current is the one
immediately following \((-b)_{[p+b]}\) in the rotation at
the vertex we reach.

In tracing a circuit of row \(p\), we write
\(a\xrightarrow{k}c\) if we enter the ladder with current
\(a\) and next enter it with current \(c\). Here \(k\) is
the number of darts we follow outside the ladder between
these two entries. In particular, \(k=0\) if we immediately
reenter the ladder.

If the four darts in~\eqref{eq:ends} belong to the same
circuit, then by \journalref{Lemma}{lem:ladder} so do all
\(6m+4\) darts of row \(p\) in the ladder. Thus, to show
that the darts of row \(p\) form a single circuit, we need
only check that the four values of \(k\) sum to the number
of darts of this row outside the ladder.

\subsection[Residue 5]{\(n\equiv5\pmod{12}\)}\label{sec:check}

We now complete the current graph for the strip prescribed in
\sect{sec:numeric}, using the first row of
\journalref{Table}{tab:ladders}. In \journalref{Fig.}{figure:five}
we draw the cases of even and odd \(s\) separately. The arrow
entering each box carries the first current on the corresponding
rail and the arrow leaving it carries the last. Between them
we insert the \(m=2s-4\) columns of \sect{sec:ladder}.
For \(s=2\), each rail is a single edge.

\Needspace{18\baselineskip}
In \journalref{Fig.}{figure:smallladders} we show how to replace
the four boxes in \journalref{Fig.}{figure:five} for \(s=2,3,4\).

\par\smallskip\noindent\begin{minipage}{\linewidth}\centering
\refstepcounter{figure}\label{figure:smallladders}%
\begin{tikzpicture}[x=1mm,y=-1mm,line cap=round,line join=round,
    font=\small,text=ink,inner sep=0pt,outer sep=0pt,
    flow/.style={postaction={decorate},decoration={markings,
      mark=at position #1 with {\arrow{Stealth[length=2mm,width=1.7mm]}}}},
    edge/.style={draw=ink,line width=.62pt,flow=.565},
    dot/.style={circle,draw=ink,fill=#1,line width=.65pt,minimum size=2.8mm},
    box/.style={draw=ink,line width=.55pt,minimum width=9mm,minimum height=6mm}]
  \foreach \x/\title in {20/{s\geq2},55/{s=2},88/{s=3},141/{s=4}}
    \node at (\x,-10) {$\title$};
  \foreach \y/\name/\first/\last/\only/\dy in
    {0/U_0/{2s+2}/{3s}/6/-3,13/L_0/{6s+1}/{5s+3}/13/3,
     30/U_1/{2s+2}/{3s}/6/-3,43/L_1/{6s+1}/{5s+3}/13/3}{
    \draw[edge] (0,\y)--(15.5,\y);
    \node[box] at (20,\y) {$\name$};
    \draw[edge] (24.5,\y)--(40,\y);
    \node at (7.75,\y+\dy) {$\first$};
    \node at (32.25,\y+\dy) {$\last$};
    \draw[edge] (48,\y)--(62,\y);
    \node at (55,\y+\dy) {$\only$};}
 
  \foreach \a/\b/\u/\l/\t in
    {70/80/8/19/.59,80/90/12/15/.59,90/106/9/18/.68,
     114/123/10/25/.59,123/132/16/19/.59,132/146/11/24/.69,
     146/155/15/20/.59,155/169/12/23/.69}{
    \foreach \y/\val/\dy in {0/\u/-3,13/\l/3,30/\u/-3,43/\l/3}{
      \draw[draw=ink,line width=.62pt,flow=\t] (\a,\y)--(\b,\y);
      \node at ({\a+\t*(\b-\a)-.85},\y+\dy) {$\val$};}}
  \foreach \x/\r in {80/-4,123/-6,146/-4}{
    \foreach \y in {0,30}{
      \draw[edge] (\x,\y)--(\x,\y+13);
      \node[left=1.25mm] at (\x,\y+6.5) {$\r$};
      \node[dot=white] at (\x,\y) {};
      \node[dot=ink] at (\x,\y+13) {};}}
  \foreach \x/\r in {90/3,132/5,155/3}{
    \draw[edge] (\x,30)--(\x,13);
    \draw[draw=ink,line width=.62pt,flow=.52,preaction={draw=white,line width=3.6pt},rounded corners=1.6mm]
      (\x,0)--(\x+4,5)--(\x+4,38)--(\x,43);
    \node[left=1.45mm] at (\x,21.5) {$\r$};
    \node[right=1.25mm] at (\x+4,21.5) {$\r$};
    \foreach \y/\fillcolor in {0/white,13/white,30/ink,43/ink}
      \node[dot=\fillcolor] at (\x,\y) {};}
\end{tikzpicture}\par\smallskip
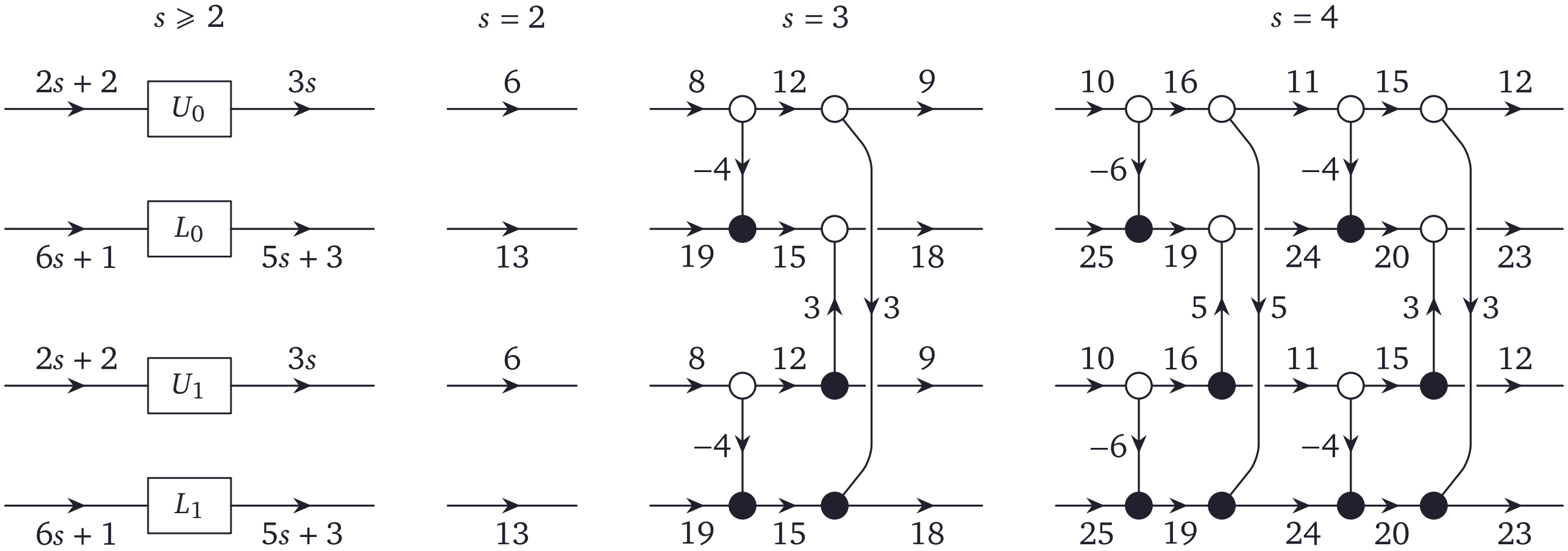
\footnotesize\textbf{Fig.~\thefigure.}\enspace The ladders for \(s=2,3,4\).
\end{minipage}\par\medskip
For instance, let \(s=3\). Since \(r_1=-4\) and \(r_2=3\),
the currents on either upper rail are \(8\), \(8-(-4)=12\)
and \(12-3=9\). If we enter the ladder along \(U_1\) with
current \(8\), we read
\[
                 8,\quad -4,\quad 15,\quad -3,\quad 9
\]
and leave along \(U_0\). From \hyperlink{fig-five-b}{Fig.~\ref*{figure:five}(b)}
we see that we immediately reenter the ladder along \(L_0\)
with current \(-18\). Thus we have \(8\mapsto9\) and
\(8\xrightarrow{0}-18\).

\input{residue_5.tex}

\begin{proposition}\label{prop:five}
For \(s\geq2\), there exists a triangular embedding of \(K_{12s+4}\)
containing a strip of triangles through the vertices
\(0,1,\ldots,12s+1\) in this order.
\end{proposition}

\begin{proof}
We verify the three conditions of \journalref{Lemma}{lem:numerical}.
Here \(M=12s+4\), \(d=2\), \(m=2s-4\) and \(c=2s-1\).
From \journalref{Table}{tab:ladders} and~\eqref{eq:ladder} we have
\(u_0=2s+2\), \(\ell_0=6s+1\), \(u_m=3s\) and \(\ell_m=5s+3\).
Substituting in the expression for \(p_i\) in \sect{sec:ladder},
we obtain \(p_i=1-i\), while \(q_i=i\).
Condition (i) holds by construction. Notice that the
current \(6s+2\) on each half-edge is its own negative
in \(\Z_M\) and that \(p+6s+2\equiv p\pmod2\).

By \sect{sec:ladder}, we need only verify (ii) at the
vertices outside the ladder.
In either drawing of \journalref{Fig.}{figure:five} we read
the three outgoing currents at each of the \(18\) remaining
vertices in cyclic order. Eleven of these triples sum to \(0\),
four to \(M\) and three to \(-M\). In each triple the subscript
changes precisely after the odd currents, giving (ii).

The only integers from \(1\) to \(6s+1\) missing from the five
intervals of \journalref{Lemma}{lem:ladder} are
\[
 1,\quad 2,\quad 2s-1,\quad 2s,\quad 2s+1,\quad 3s+1,\quad
 3s+2,\quad 4s+1,\quad 4s+2,\quad 5s+1,\quad 5s+2.
\]
From \journalref{Fig.}{figure:five} we see that each of
these eleven integers \(\alpha\) occurs precisely once in
each row outside the ladder. Since the reverse darts
have subscripts \(\alpha\) and \(1+\alpha\) modulo two, we
also have \(-\alpha\) once in each row. Counting the half-edge
in each row, we have \(2\cdot11+1=23\) darts of each row
outside the ladder.

Since \(m\) is even for every \(s\), we use~\eqref{eq:passages}
in both drawings. Beginning with \(u_0\) in each row, we trace
the circuit in \journalref{Fig.}{figure:five} and obtain the
following successive entries into the ladder.
\begin{center}
\setlength{\tabcolsep}{9pt}\renewcommand{\arraystretch}{1.4}
\begin{tabular}{@{}lcc@{}}
\toprule
 & Row \([0]\) & Row \([1]\)\\
\midrule
\(s\) even &
\(u_0\xrightarrow{5}{-u_m}\xrightarrow{7}{-\ell_m}\xrightarrow{4}\ell_0\xrightarrow{7}u_0\)&
\(u_0\xrightarrow{0}{-\ell_m}\xrightarrow{0}\ell_0\xrightarrow{12}{-u_m}\xrightarrow{11}u_0\)\\
\(s\) odd &
\(u_0\xrightarrow{0}{-\ell_m}\xrightarrow{4}\ell_0\xrightarrow{5}{-u_m}\xrightarrow{14}u_0\)&
\(u_0\xrightarrow{6}{-\ell_m}\xrightarrow{0}\ell_0\xrightarrow{6}{-u_m}\xrightarrow{11}u_0\)\\
\bottomrule
\end{tabular}
\end{center}
Suppose, for instance, that we enter the ladder with \(u_0\)
in row \([0]\). We leave with \(u_m=3s\). Since the dart
leaving along \(U_i\) has subscript \(p_i-u_m\), we have
\(1-i-3s\equiv0\pmod2\), or \(i\equiv1-s\pmod2\).
Thus for even \(s\) we leave along \(U_1\) and read
\[
 -3s-2,\quad -5s-1,\quad 1-2s,\quad 3s+2,\quad 6s+2
\]
before reentering along \(U_1\) with \(-3s\), giving
\(u_0\xrightarrow{5}{-u_m}\). For odd \(s\) we leave along
\(U_0\) and immediately reenter along \(L_0\) with \(-5s-3\),
giving \(u_0\xrightarrow{0}{-\ell_m}\).

In each case we enter the ladder along all four darts
in~\eqref{eq:ends} before first returning to the dart carrying
\(u_0\). Thus by \journalref{Lemma}{lem:ladder} we have followed
all \(6m+4\) darts of this row in the ladder. The four counts
sum to \(23\) and, since this is our first return, the \(23\)
darts we have followed outside the ladder are distinct. Hence
the darts of each row form a single circuit of length
\(6m+4+23=M-1\) whose log contains every nonzero element
of \(\Z_M\) precisely once, as required in (iii).

By \journalref{Lemma}{lem:numerical} we therefore have a
triangular embedding of \(K_{12s+4}\). To obtain our strip,
consider the outgoing currents at \(\mathbf{1}_0\) and
\(\mathbf{2}_1\). In cyclic order these are \((1,1,-2)\)
and \((2,-1,-1)\), respectively. Since the first currents
belong to rows \([0]\) and \([1]\), we take \(i=2j\) at
\(\mathbf{1}_0\) and \(i=2j+1\) at \(\mathbf{2}_1\), giving
the faces
\[
 (2j,2j+1,2j+2)\qquad\text{and}\qquad(2j+1,2j+3,2j+2),
\]
respectively. As \(j\) runs from \(0\) to \(6s-1\), these
give all \(12s\) faces of our strip through
\(0,1,\ldots,12s+1\) in this order.
\end{proof}

The Hamiltonian path \(P=(12s+2,0,1,\ldots,12s+1,12s+3)\)
joins the two vertices outside our strip and contains every
interior edge of the strip. Thus by \journalref{Lemma}{lem:strip}
we obtain an embedding of \(K_n-C_n\) on the same surface.

\subsection[Residue 1]{\(n\equiv1\pmod{12}\)}\label{sec:one}

For \(n=12s+1\), \(s\geq3\), we take \(M=12s\) and use an
index-4 current graph as in the constructions of Pengelley
and Jungerman~\cite{PengelleyJungerman} and Korzhik~\cite{Korzhik}
for \(K_{12s}\). We also require a strip through \(12s-2\)
vertices, which we again take in arithmetic progression,
say with common difference \(U\).

In \journalref{Fig.}{figure:one} the four purple arrows carry
\(U\), one in each row. Two enter \(\mathbf{2}_1\) and two
enter \(\mathbf{2}_3\), so the outgoing currents at either
vertex are \(2,-U,-U\). Thus by Kirchhoff's current law
\[
 2-U-U\equiv0\pmod{12s},\qquad\text{or equivalently}\qquad
 2U\equiv2\pmod{12s}.
\]
The two solutions in \(\Z_{12s}\) are \(1\) and \(1-6s\).
Taking \(U=1\) would repeat the current \(1\) in each row,
since it already occurs outside the purple cycle. We therefore let
\[
             U=1-6s,\qquad w_j=2s+jU,\qquad 0\leq j<M.
\]
Since \(U^2\equiv1\pmod{12s}\), the \(w_j\) are all distinct.
Further, \(w_{j+2}=w_j+2U=w_j+2\), so \(w_{j+4}=w_j+4\).
Thus, since we are using four rows, it suffices to prescribe
the first four faces of our strip.

To obtain these faces we replace each \(j\) in~\eqref{eq:firstfour}
by \(w_j\). We write the first two beginning at \(w_1\) and the
next two beginning at \(w_3\). We chose \(w_0=2s\) so that
\[
 w_1=1-4s\equiv1\pmod4,\qquad
 w_3=w_1+2\equiv3\pmod4.
\]
Thus the first outgoing current belongs to row \(1\) for
the first two faces and to row \(3\) for the last two.
Taking successive differences around these faces, we obtain,
for \(q=1,3\),
\[
\begin{array}{c@{\qquad}c@{\qquad}c}
\mathbf{1}_q & (w_q,w_{q+1},w_{q-1}) & (U,-2,U)\\[3pt]
\mathbf{2}_q & (w_q,w_{q+2},w_{q+1}) & (2,-U,-U).
\end{array}
\]

As in \journalref{Fig.}{figure:five}, we draw the two cases
separately according to the parity of \(s\). Here \(m=2s-6\)
and we have four upper and four lower rails. Since we take
subscripts modulo four, the boxes \(L_0\) and \(L_{s+1}\)
mark the ends of the same rail precisely when
\(s\equiv3\pmod4\).

\input{residue_1.tex}
\clearpage

The two leaves \(\mathbf{z}_2\) and \(\mathbf{z}_3\) in
\journalref{Fig.}{figure:one} have outgoing currents
\((4s)_{[2]}\) and \((-4s)_{[3]}\), respectively. Since
(ii) of \journalref{Lemma}{lem:numerical} does not apply
at either leaf, we show directly that each gives triangular
faces.

Let \(a_{[p]}\) denote either of these currents. We enter
the leaf along the dart carrying \(-a\) and must leave along
its reverse. Thus we read \(-a,a\) consecutively in row \(p\).

Suppose \(i\equiv p\pmod4\). Then \(i+a\) immediately follows
\(i-a\) in the rotation at \(i\). Since \(4\mid a\), the
vertices \(i+a\) and \(i+2a\) also use row \(p\). Thus,
beginning with the dart from \(i\) to \(i+a\), we continue
to \(i+2a\) and then to \(i+3a=i\), since \(a\) has order
three in \(\Z_{12s}\). Hence we obtain the triangular face
\((i,i+a,i+2a)\).

Condition (i) holds by construction. Since \(6s\) is its
own negative in \(\Z_{12s}\), the reverse of the dart
carrying \(6s\) in row \(p\) carries \(6s\) in row \(p+6s\),
taking subscripts modulo four. For even \(s\) this is row
\(p\). Since \(6s\) occurs only once in this row, the dart
is its own reverse, giving a half-edge in each row. For
odd \(s\) the reverse belongs to row \(p+2\). Thus the
darts in rows \([0]\) and \([2]\) give one edge and those
in rows \([1]\) and \([3]\) give another.

By \sect{sec:ladder}, we need only verify (ii) at the \(46\)
vertices of degree three outside the ladder. Here
\(p_i\equiv i-2s\pmod4\) and \(q_i=i\). At each of these
vertices, adding an outgoing current to its subscript gives,
modulo four, the subscript of the next current in cyclic
order. Writing \(6s\) for \(-6s\), we find that \(32\) of
the \(46\) triples sum to zero, eight to \(M\) and six
to \(-M\).

The integers from \(1\) to \(6s\) missing from the five intervals
of \journalref{Lemma}{lem:ladder} are precisely those in
\[
 [1,2],\quad [2s-3,2s+1],\quad [3s,3s+1],\quad
 [4s-1,4s+1],\quad [5s-1,5s],\quad [6s-1,6s].
\]
Since \(U=1-6s\), the purple edges give \(\pm(6s-1)\) once in
each row. Each of the remaining integers other than \(6s\)
labels four arrows, one in each row. Taking both signs and
counting \(6s\) only once, we have \(31\) darts in each row
outside the ladder.

If \(b\) follows \(a\) at a vertex of degree three outside
the ladder, we read \(-a,b\) consecutively in the row given
by the subscript of \(b\). In either drawing of
\journalref{Fig.}{figure:one}, whenever this subscript changes
on replacing \(s\) by \(s+2\), we find the same three currents
in the same cyclic order at a second vertex. The subscripts
of \(b\) at these two vertices differ by two and are
interchanged, so we still read \(-a,b\) in the same two rows.
Since the subscripts at the leaves are fixed, we need only
distinguish between even and odd \(s\).

Beginning with \(u_0=2s+2\) and using~\eqref{eq:passages}, we
obtain the following successive entries into the ladder.
\begin{center}
\setlength{\tabcolsep}{9pt}\renewcommand{\arraystretch}{1.35}
\begin{tabular}{@{}ccc@{}}
\toprule
Row & \(s\) even & \(s\) odd\\
\midrule
\([0]\) & \(u_0\xrightarrow{4}{-\ell_m}\xrightarrow{5}\ell_0\xrightarrow{14}{-u_m}\xrightarrow{8}u_0\) &
\(u_0\xrightarrow{4}{-\ell_m}\xrightarrow{5}\ell_0\xrightarrow{14}{-u_m}\xrightarrow{8}u_0\)\\
\([1]\) & \(u_0\xrightarrow{4}{-\ell_m}\xrightarrow{4}{-u_m}\xrightarrow{18}\ell_0\xrightarrow{5}u_0\) &
\(u_0\xrightarrow{4}{-\ell_m}\xrightarrow{4}{-u_m}\xrightarrow{1}\ell_0\xrightarrow{22}u_0\)\\
\([2]\) & \(u_0\xrightarrow{4}{-\ell_m}\xrightarrow{5}\ell_0\xrightarrow{4}{-u_m}\xrightarrow{18}u_0\) &
\(u_0\xrightarrow{4}{-\ell_m}\xrightarrow{5}\ell_0\xrightarrow{4}{-u_m}\xrightarrow{18}u_0\)\\
\([3]\) & \(u_0\xrightarrow{4}{-\ell_m}\xrightarrow{3}{-u_m}\xrightarrow{1}\ell_0\xrightarrow{23}u_0\) &
\(u_0\xrightarrow{4}{-\ell_m}\xrightarrow{3}{-u_m}\xrightarrow{16}\ell_0\xrightarrow{8}u_0\)\\
\bottomrule
\end{tabular}
\end{center}
For instance, in row \(p\) we leave the ladder with \(u_m=3s-1\).
If \(p\) and \(s\) have the same parity we read
\[
 5s,\quad 3s+1,\quad 3s,\quad 5s-1
\]
before reentering with \(-\ell_m=-5s-1\). Otherwise we interchange
the two middle currents.

In each case we first return to the dart with which we began
after all four passages and \(31\) intervening darts. Thus by
\journalref{Lemma}{lem:ladder} each row gives a single circuit
whose log contains all \(31+4+6(2s-6)=M-1\) nonzero elements
of \(\Z_M\) precisely once.

Thus, by (iii), our four rows give a rotation system for
\(K_{12s}\). At each vertex of degree three we obtain triangular
faces as in \journalref{Lemma}{lem:numerical}, and we have already seen
that the same holds at the two leaves. Hence we have a triangular
embedding of \(K_{12s}\).

Adding four repeatedly to each vertex of our first four faces
gives the desired strip through \(w_0,w_1,\ldots,w_{M-3}\).
We may now apply \journalref{Lemma}{lem:strip} with
\[
 P=(w_{M-2},w_0,w_1,\ldots,w_{M-3},w_{M-1}).
\]

\subsection[Residue 8]{\(n\equiv8\pmod{12}\)}\label{sec:eight}

Let \(n=12s+8\), \(s\geq7\), so that \(M=12s+7\). We use an index-1 current graph, so adding any element of \(\Z_M\) to each vertex of
a face again gives a face. Thus we can no longer take the
vertices of our strip in arithmetic progression. Indeed, if
\(U\) were the common difference, adding \(U\) to each vertex
of the first face \((w_0,w_1,w_2)\) would give the face
\((w_1,w_2,w_3)\). But then we would traverse the edge
\(\{w_1,w_2\}\) in the same direction in both faces.

We take \(\ell=12\) and \(h=-12\) in~\eqref{eq:block}, so that
\(w_{j+12}=w_j-12\) and it suffices to prescribe the first
twelve faces of our strip.

We write \(w_0,w_1,\ldots,w_{11}\) in the first row and
each subsequent vertex \(w_{j+12}\) immediately below \(w_j\).
Since our strip has \(12s+5\) vertices, the first five columns
have \(s+1\) entries each and the remaining seven have \(s\)
each. In each column we
obtain every entry after the first by subtracting twelve.
Thus, if a column begins with \(z\), subtracting twelve once
more from its last entry gives
\[
 z-12(s+1)\equiv z-5\qquad\text{or}\qquad
 z-12s\equiv z+7\pmod M\text{, respectively.}
\]

\Needspace{6\baselineskip}
We choose the first twelve vertices so that, beginning at
\(0\) and repeatedly subtracting twelve, we visit all twelve
columns in succession. Take
\[
             W=(0,8,18,-5,13,3,-10,4,10,11,-3,17).
\]
\Needspace{6\baselineskip}
For instance, subtracting twelve from the last entry of
the first column gives \(-5\), the first entry of the fourth
column. Continuing in this manner, we visit the columns in
the following order, denoting each by its first entry.
\[
 0,\ -5,\ -10,\ -3,\ 4,\ 11,\ 18,\ 13,\ 8,\ 3,\ 10,\ 17.
\]
Since \(\gcd(12,12s+7)=1\), repeatedly subtracting twelve visits every vertex precisely once before returning to \(0\). Thus the vertices of our strip are distinct. Subtracting twelve successively from the last entry of the column beginning with \(17\) gives \(24\) and \(12\), the two vertices outside the strip.

We now determine the first twelve faces of our strip. These
involve the twelve vertices of \(W\) followed by \(-12\)
and \(-4\). Suppose we take \((0,8,18)\) as our first face.
Since the orientations alternate along our strip, our fourth
face is \((-5,3,13)\). Notice that we obtain this face simply
by subtracting five from each vertex of the first.

Similarly, we obtain the fifth face by subtracting five
from each vertex of the second, and the ninth and tenth
by adding seven to each vertex of the sixth and seventh,
respectively. Since we use a single row, faces obtained
from one another in this way correspond to the same vertex
of our current graph. Thus we require only eight vertices
of our current graph to prescribe all twelve faces.

Taking successive differences around these faces in order,
we obtain the outgoing currents at the following vertices
of \journalref{Fig.}{figure:eight}.
\[
  \mathbf{1}_0,\mathbf{2}_0,\mathbf{3}_0,\mathbf{1}_0,
  \mathbf{2}_0,\mathbf{4}_0,\mathbf{5}_0,\mathbf{6}_0,
  \mathbf{4}_0,\mathbf{5}_0,\mathbf{7}_0,\mathbf{8}_0.
\]

Consider now the vertices \(\mathbf{U}_0\) and
\(\mathbf{L}_0\). From \journalref{Fig.}{figure:eight},
the two outgoing currents at \(\mathbf{U}_0\) other than
that on the upper rail are \(16\) and \(19\). Similarly,
at \(\mathbf{L}_0\) they are \(-7\) and \(-26\).
Thus, by Kirchhoff's current law, we require the initial
currents on the upper and lower rails to be \(-35\) and
\(33\), respectively.

From \journalref{Table}{tab:ladders} we have \(u_0=2s+7\) and
\(\ell_0=6s-2\). Notice, however, that
\[
 -6(2s+7)\equiv-35,\qquad
 -6(6s-2)\equiv33\pmod{12s+7}.
\]
We therefore multiply each current on the rails and rungs
given by~\eqref{eq:ladder} by \(-6\). Since
\(\gcd(6,12s+7)=1\), multiplication by \(-6\) is an
automorphism of \(\Z_M\), so distinct nonzero currents remain distinct and nonzero.

The two rails run from \(\mathbf{U}_0,\mathbf{L}_0\) to
\(\mathbf{P}_0,\mathbf{P}_8\), respectively, with \(m=2s-14\).

\clearpage
\input{residue_8.tex}

We now verify the three conditions of \journalref{Lemma}{lem:numerical}.
Since \(d=1\) we omit subscripts on the currents and take the
negative on each reverse dart. At \(\mathbf{1}_0,\ldots,\mathbf{8}_0\)
the currents are successive differences around faces. At
\(\mathbf{9}_0,\ldots,\mathbf{19}_0\) the sum is zero by direct
addition. Preceding the currents on the gold path by
\(-6u_m\equiv6s+14\) and following them by \(6\ell_m\equiv6s+16\)
gives the successive differences
\[
 -3,\quad 4,\quad -17,\quad 5,\quad 2,\quad -15,\quad 9,\quad -2,\quad 19,
\]
precisely the currents on the darts directed towards
\(\mathbf{P}_0,\ldots,\mathbf{P}_8\), respectively. Thus
Kirchhoff's current law holds at every vertex.

To compare the currents with the five intervals of \journalref{Lemma}{lem:ladder},
we undo the multiplication by \(-6\). Since \(-6(2s+1)\equiv1\pmod M\),
multiplying \(6q+a\) by \(2s+1\) gives \(a(2s+1)-q\) modulo \(M\).
The \(35\) edges outside the ladder and the gold path carry
\(1,2,\ldots,29,31,37,43,49,55,61\). Grouping these currents by
their residues modulo six, we obtain, up to sign,
\[
 [1,4],\qquad [2s-9,2s+6],\qquad [4s-2,4s+7],\qquad [6s-1,6s+3].
\]
Writing \(6s+c_i\) for the current on
\(\mathbf{P}_i\to\mathbf{P}_{i+1}\), we obtain \(c_i(2s+1)-s\),
giving in order, up to sign,
\[
 3s+3,\quad 5s+1,\quad 5s+2,\quad 5s+3,\quad
 3s+2,\quad 3s+4,\quad 3s+1,\quad 5s+4.
\]
These eight values are precisely the integers in the two remaining intervals, \([3s+1,3s+4]\) and \([5s+1,5s+4]\).

Returning to the currents of \journalref{Fig.}{figure:eight},
we obtain the following successive entries into the ladder.
\[
 -6u_0\xrightarrow{47}6u_m\xrightarrow{5}6\ell_m
 \xrightarrow{33}{-6\ell_0}\xrightarrow{1}{-6u_0}.
\]
The circuit first returns to \(-6u_0\) after all four passages and \(47+5+33+1=86\) intervening darts. Since \(86=2\cdot43\), it accounts for every dart outside the ladder. By \journalref{Lemma}{lem:ladder}, its log has \(86+4+6(2s-14)=12s+6=M-1\) entries.

Thus we have a triangular embedding of \(K_{12s+7}\) containing
the first twelve faces of our strip. Subtracting twelve repeatedly from each vertex of
these faces gives the remaining faces of our strip.

Placing \(24\) before the first vertex of our strip and
\(12\) after the last gives the Hamiltonian path \(P\)
required by \journalref{Lemma}{lem:strip}.

\section{A common strip for residues 4, 6 and 7}\label{sec:near}

For this section we fix \(s\geq4\) and let \(n=12s+r\) vary with
\(r\in\{4,6,7\}\). Put \(M=12s+3\). For \(r=4\) we begin, as before, with
\(K_{n-1}=K_M\). For \(r=6\) we adjoin to \(K_M\) two vertices
\(u,v\), and for \(r=7\) three vertices \(u,v,w\). In either
case the additional vertices are pairwise nonadjacent and
each is adjacent to every original vertex.

Thus in each case we begin with \(n-1\) vertices. We construct
a triangular embedding of each of these graphs containing
the same strip of triangles through \(M-1\) of the \(M\)
original vertices. 

\subsection{Moving the missing edge}\label{sec:move}

For \(r=4\), suppose we insert \(x\) using the entire strip.
Then \(x\) has degree \(M-1=n-2\). Since its degree in
\(K_n-C_n\) must be \(n-3\), exactly one of the four edges
we still have to delete must be incident with \(x\).

For \(r=6,7\), both \(u\) and \(v\) lie outside the strip.
If we insert \(x\) in the same way, then \(u,v,x\) form a
triangle in the complement. Since no Hamiltonian cycle can
contain all three edges of this triangle, we cannot obtain
\(K_n-C_n\) simply by deleting edges.

Suppose we have the two triangular faces
\(\{p,q,u\}\) and \(\{p,q,v\}\), where \(\{u,v\}\) is
missing. Deleting their common edge \(\{p,q\}\) gives a
quadrilateral face in which we may insert the other diagonal
\(\{u,v\}\). We call this operation a \emph{flip}.

Suppose now that we wish to restore \(\{p,q\}\) without
again deleting \(\{u,v\}\). If there is some other edge
\(\{a,b\}\) common to two triangular faces \(\{a,b,p\}\)
and \(\{a,b,q\}\), we may flip \(\{a,b\}\) to \(\{p,q\}\) (see, for instance,
Gross~\cite[p.~247]{Gross}).
Thus, upon performing these two flips, we have restored
\(\{u,v\}\) and deleted \(\{a,b\}\), preserving our
triangulation and its genus. The successive missing edges are
\begin{equation}\label{eq:move}
    \{u,v\}\quad\longrightarrow\quad \{p,q\}
    \quad\longrightarrow\quad \{a,b\}.
\end{equation}
\par\medskip\noindent\begin{minipage}{\linewidth}\centering
\refstepcounter{figure}\label{figure:move}%
\pdfbookmark[3]{Figure \thefigure. Moving the missing edge}{diagram-move}%
\begin{tikzpicture}[x=1mm,y=1mm,line cap=round,line join=round,
    font=\small,text=ink,inner sep=0pt,outer sep=0pt,
    rim/.style={draw=ink,line width=.72pt},
    diagonal/.style={line width=1.05pt}]
  \definecolor{flipgold}{HTML}{936A00}
  \foreach \stage/\leftcol/\rightcol in
      {0/stripviolet/stripviolet,1/flipgold/stripviolet,2/flipgold/flipgold}{
    \begin{scope}[xshift=\stage*56mm]
      \foreach \side/\shadecol in {-1/\leftcol,1/\rightcol}{
        \begin{scope}[xscale=\side]
          \draw[rim,fill=\shadecol!10]
            (0,12) .. controls (7,12) and (13,6) .. (16,0)
                   .. controls (13,-6) and (7,-12) .. (0,-12)
                   -- (5.5,0) -- cycle;
        \end{scope}}
      \ifnum\stage=0
        \draw[diagonal,stripviolet]
          (0,12) .. controls (-13,7.5) and (-13,-7.5) .. (0,-12);
      \else
        \draw[diagonal,flipgold] (-16,0)--(-5.5,0);
      \fi
      \ifnum\stage=2
        \draw[diagonal,flipgold]
          (0,12) .. controls (13,7.5) and (13,-7.5) .. (0,-12);
      \else
        \draw[diagonal,stripviolet] (5.5,0)--(16,0);
      \fi
      \foreach \name/\xx/\yy/\where in
          {p/0/12/above,q/0/-12/below,u/-16/0/left,
           v/-5.5/0/right,a/5.5/0/left,b/16/0/right}{
        \fill[ink] (\xx,\yy) circle[radius=1.55pt];
        \node[\where=4pt] at (\xx,\yy) {$\name$};}
    \end{scope}}
  \foreach \xx in {28,84}
    \draw[ink,-{Stealth[length=5.6pt,width=4.65pt]},line width=.73pt]
      (\xx-5,0)--(\xx+5,0);
\end{tikzpicture}
\par\smallskip
\footnotesize\textbf{Fig.~\thefigure.}\enspace
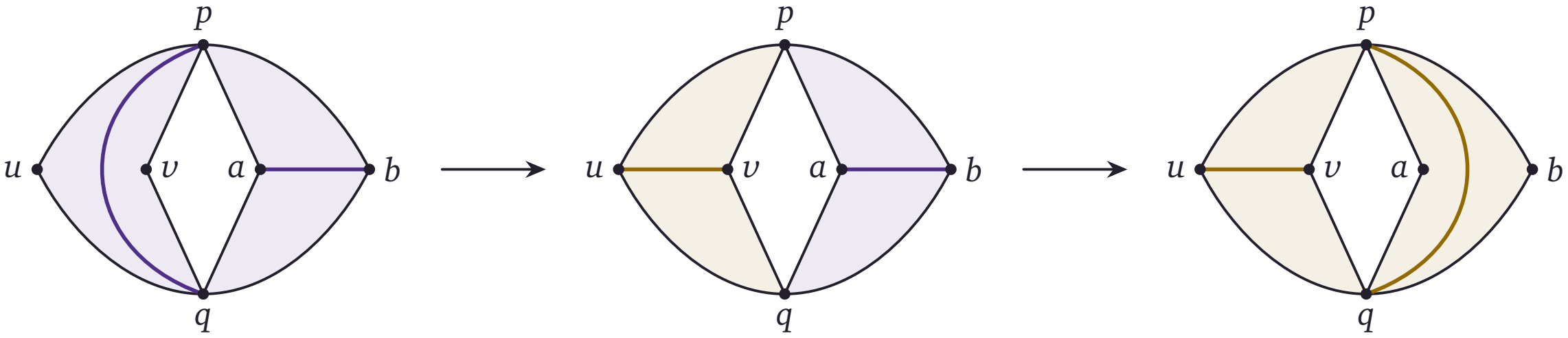
We remove \(\{p,q\}\) in the first flip and restore it in the second.
\end{minipage}\par\medskip

\Needspace{8\baselineskip}
\subsection{The first six faces of the strip}\label{sec:four}
\begingroup\compactdisplays
In~\eqref{eq:block} we require \(\ell\) to be even.
In each case we use an index-3 current graph. Recall from
\sect{sec:numeric} that adding a multiple of the index to
each vertex of a face again gives a face. We therefore take
\(h\) to be a multiple of three.
If \(\ell=2\) or \(4\), then \(w_{i+4}\equiv w_i\pmod3\).
Some residue modulo three occurs at least twice among
the first four vertices and hence at least twice in each
of the first \(3s\) blocks of four. This would give us at
least \(6s\) distinct vertices in a residue class containing
only \(4s+1\) elements of \(\Z_M\).

We therefore take \(\ell=h=6\) and put
\begin{equation}\label{eq:jointstrip}
 W=(1,0,3,5,2,4),\qquad S=(W,W+6,\ldots,W+12s-6,-2,-3).
\end{equation}
Since \(W+6j\) consists of the integers from \(6j\)
through \(6j+5\), our strip contains every element of
\(\Z_M\) other than \(-1\) precisely once. Further,
\(-2\) and \(-3\) are precisely the first two entries
of \(W+12s\). Thus \(w_{i+6}=w_i+6\) throughout our
strip, and it suffices to prescribe its first six faces.
We denote these in order by \(F_1,\ldots,F_6\), beginning
with \(F_1=(1,3,0)\).
\par\endgroup

\Needspace{5\baselineskip}
\subsection{The three current graphs}\label{sec:jointgraphs}
\begingroup\compactdisplays[4pt]
Using the currents in \eqref{eq:ladder}, we take the outgoing currents at \(\mathbf{1}_0\) in each of our three current graphs to be \(-6s-1,3s,3s+1\), in this order. For \(i=0\), the face formula in
\journalref{Lemma}{lem:numerical} then prescribes the face
\((0,-6s-1,-3s-1)\).
To obtain \(F_1=(1,3,0)\) from this face, we relabel each
vertex \(i\) by \(4i+1\).

Since the dart
from \(i\) to \(j\) now gives the difference \(4(j-i)\) and
\(4(3s+1)\equiv1\pmod M\), we obtain the outgoing currents
by multiplying the successive differences around each face
by \(3s+1\). Further, since \(4i+1\equiv i+1\pmod3\),
subtracting one from the first label of each face gives the
subscript of the first current modulo three. Denoting the
three outgoing currents by \(a,b,-a-b\), we obtain the
following table.\looseness=-1

\begin{currenttable}\renewcommand{\arraystretch}{1.06}
\begin{tabular}{@{}crrl@{}}
\toprule
Vertex & \(a\) & \(b\) & Face\\\midrule
\(\mathbf{1}_0\)&\(-6s-1\)&\(3s\)&\(F_1=(1,3,0)\)\\
\(\mathbf{2}_2\)&\(-6s-1\)&\(-3s-2\)&\(F_2=(3,5,0)\)\\
\(\mathbf{3}_2\)&\(-3s-1\)&\(-3s\)&\(F_3=(3,2,5)\)\\
\(\mathbf{4}_1\)&\(-6s-1\)&\(3s+1\)&\(F_4=(2,4,5)\)\\
\(\mathbf{5}_0\)&\(3s\)&\(6s+1\)&\(F_5=(7,4,2)\)\\
\(\mathbf{6}_0\)&\(-3s-1\)&\(6s+1\)&\(F_6=(7,6,4)\)\\
\bottomrule
\end{tabular}
\end{currenttable}

The seventh face of our strip is
\(F_1+6=(7,9,6)\), which shares the edge \(\{6,7\}\)
with \(F_6\). Thus we return from \(\mathbf{6}_0\) to
\(\mathbf{1}_0\), completing the purple cycle.

Notice, however, that \(F_1+3=(4,6,3)\) also corresponds
to \(\mathbf{1}_0\), since adding three preserves both
the currents and their subscripts. This face shares the
edge \(\{4,6\}\) with \(F_6\). Thus we have two parallel
edges joining \(\mathbf{1}_0\) and \(\mathbf{6}_0\).

For \(r=6,7\), the neighbors of each additional vertex \(y\)
are precisely the elements of \(\Z_M\). Thus \(y\) must occur
precisely once in each row. We determine the rotation at \(y\)
from the faces containing \(y\).

For instance, to obtain the face \((0,-4,u)\) before
relabelling, we require \(u,-4\) consecutively in row \(0\)
and \(-4,0\) consecutively in the rotation at \(u\).

More generally, suppose we use \(d\) rows. In each row \(p\)
we place a nonzero step \(a_{[p]}\in\Z_M\) immediately after
\(y\). Writing \(\alpha=a_{[p]}\), we require the faces
\begin{equation}\label{eq:letter}
             (i,i+\alpha,y),\qquad i\equiv p\pmod d.
\end{equation}
Thus we require \(-\alpha,y\) consecutively in row \(p+\alpha\)
and \(i+\alpha,i\) consecutively in the rotation at \(y\).

Hence the inverse of the rotation at \(y\) is given by
\(i\mapsto i+a_{[p]}\) for \(i\equiv p\pmod d\).
We need only verify that this map is a single cycle. For this we use Theorem~2.1.3 of Gross and Tucker~\cite{GT}.

\begin{lemma}\label{lem:letter}
Let \(d\mid M\). Suppose that the map \(p\mapsto p+a_{[p]}\),
taken modulo \(d\), is a single cycle on the \(d\) subscripts
and that
\begin{equation}\label{eq:lettertest}
    \gcd\left(\frac{\sum_p a_{[p]}}{d},\frac{M}{d}\right)=1.
\end{equation}
Then the faces in~\eqref{eq:letter} give a single cyclic
rotation at \(y\).
\end{lemma}

\begin{proof}
Beginning at any \(i\in\Z_M\), we first return to its
subscript after \(d\) steps, having added each \(a_{[p]}\)
precisely once. Thus \(A=\sum_p a_{[p]}\) is a multiple
of \(d\) and, by~\eqref{eq:lettertest}, has order \(M/d\)
in \(\Z_M\). Hence we first return to \(i\) after
\(d(M/d)=M\) steps.
\end{proof}

\Needspace{8\baselineskip}
We represent \(y\) in our current graph by a vertex
\(\mathbf{y}\) of degree \(d\) with outgoing currents
\(a_{[p]}\), taken in the cyclic order of the subscripts
given in \journalref{Lemma}{lem:letter}.

\Needspace{10\baselineskip}
We call a vertex of degree three in our current graph an
\emph{ordinary vertex} if it corresponds to a triangular face
whose three vertices are labelled by group elements.
At \(\mathbf{y}\) we require the conditions of
\journalref{Lemma}{lem:letter} in place of Kirchhoff's
current law. In the terminology of
Sun~\cite[Section~3]{SunCritical}, \(\mathbf{y}\) is then
a \emph{vortex}~of~type~(V1).

In the log of circuit \(p\) we insert \(y\) immediately
before \(a_{[p]}\). Since we do so only when passing through
\(\mathbf{y}\), the consecutive entries prescribed at each
ordinary vertex are unchanged. Hence these vertices again
give triangular faces as in \journalref{Lemma}{lem:numerical}.

Under the relabelling \(i\mapsto4i+1\), a step \(a_{[p]}\)
in the inverse rotation at \(y\) becomes \(4a_{[p]}\).
Since \(4i+1\equiv i+1\pmod3\), the steps for labels
congruent to \(0,1,2\) modulo three are
\(4a_{[2]},4a_{[0]},4a_{[1]}\), respectively.\looseness=-1

\begin{currenttable}
\renewcommand{\arraystretch}{1.06}
\setlength{\tabcolsep}{7pt}
\begin{tabular}{@{}ccrrrl@{}}
\toprule
\(r\)&Vertex&\(a_{[0]}\)&\(a_{[1]}\)&\(a_{[2]}\)&Steps in the strip\\\midrule
\(6,7\)&\(\mathbf{u}\)&\(-4\)&\(-3s-1\)&\(-3s+2\)&\((11,-16,-1)\)\\
\(6\)&\(\mathbf{v}\)&\(-3s+1\)&\(-3s+1\)&\(-2\)&\((-8,7,7)\)\\
\(7\)&\(\mathbf{v}\)&\(3s+2\)&\(3s-1\)&\(3s+2\)&\((5,5,-7)\)\\
\(7\)&\(\mathbf{w}\)&\(-3s-2\)&\(3s+4\)&\(-3s-2\)&\((-5,-5,13)\)\\
\bottomrule
\end{tabular}
\end{currenttable}

Consider the steps in the last column of the table.
In each triple all three steps are congruent and nonzero
modulo three. Thus in each case the three subscripts form
a single cycle. Further, the sums of the steps are
\(-6,6,3,3\), respectively. Dividing by three, we obtain
\(-2,2,1,1\), each relatively prime to \(M/3=4s+1\).
Thus by \journalref{Lemma}{lem:letter} we obtain a single
rotation at \(u\) and \(v\) for \(r=6,7\) and also at \(w\)
for \(r=7\).

We draw the current graphs for \(r=4,6,7\) in
\journalref{Figs.}{figure:four}, \ref{figure:six}
and~\ref{figure:seven}, respectively.
Here \(m=2s-8\), \(p_i=i+s\) and \(q_i=i\) modulo three, with
\(u_0=2s+1\), \(\ell_0=6s\), \(u_m=3s-3\) and \(\ell_m=5s+4\).
In each drawing we use pairs of boxes for the six edges
carrying \(2\) or \(3s+3\).

\input{residue_4.tex}
\input{residue_6.tex}
\input{residue_7.tex}

Condition (i) of \journalref{Lemma}{lem:numerical} holds by
construction. At each ordinary vertex outside the ladder
the outgoing currents in cyclic order have the subscripts
in (ii) and sum to \(0\), \(M\) or \(-M\). In (iii) we
also require each of the \(r-4\) additional vertices to
occur precisely once in each log.

The integers from \(1\) to \(6s+1\) missing from the five intervals
of \journalref{Lemma}{lem:ladder} are precisely
\[
 1,\ldots,7,\qquad 2s,\qquad 3s-2,\ldots,3s+4,\qquad
 5s-3,\ldots,5s+3,\qquad 6s+1.
\]
Each labels three edges outside the ladder, one in each row.
Taking both signs, we have \(46\) darts in each row outside
the ladder.
\par\endgroup

\clearpage

If \(b\) follows \(a\) at an ordinary vertex outside the ladder,
we read \(-a,b\) consecutively in the row given by the subscript
of \(b\). Whenever this subscript depends on \(s\), the same
triple occurs at three vertices, giving this pair in all three rows.
The subscripts at the vortices are fixed. Thus in each row the
order in which we read the currents outside the ladder and
enter the four passages is independent of \(s\).

Beginning with \(u_0\) in row \(p\) and using~\eqref{eq:passages},
we obtain the following successive entries into the ladder.

\begin{currenttable}
\begin{tabular}{@{}lc@{}}
\toprule
\((r,p)\) & Successive entries\\
\midrule
\((4,0)\) & \(u_0\xrightarrow{1}{-\ell_m}\xrightarrow{8}\ell_0\xrightarrow{21}{-u_m}\xrightarrow{16}u_0\)\\
\((6,2)\) & \(u_0\xrightarrow{1}{-\ell_m}\xrightarrow{9}{-u_m}\xrightarrow{19}\ell_0\xrightarrow{17}u_0\)\\
All other pairs & \(u_0\xrightarrow{0}\ell_0\xrightarrow{4}{-u_m}\xrightarrow{40}{-\ell_m}\xrightarrow{2}u_0\)\\
\bottomrule
\end{tabular}
\end{currenttable}
For instance, we leave the ladder along \(U_{p-s}\) with
\(3s-3\). For \((r,p)=(4,0)\) or \((6,2)\) we read \(-7\)
and reenter with \(-\ell_m\). In the remaining seven cases
we immediately enter \(L_p\) with \(6s\). Leaving with \(5s+4\),
we read
\[
 5s-3,\quad 5s+2,\quad -2s,\quad 3s+3
\]
before reentering with \(-u_m\).

In each case the four entries occur in a single circuit
and the four counts sum to \(46\). Thus by
\journalref{Lemma}{lem:ladder} the darts of each row form
a single circuit. Since each vortex has precisely one
outgoing dart in each row, we insert the corresponding
vertex precisely once in each log.

Hence we have the desired triangular embeddings. Upon
relabelling \(i\) by \(4i+1\), we obtain \(F_1,\ldots,F_6\)
from the first six vertices of each current graph. Adding six
repeatedly gives our strip \(S\).

\Needspace{13\baselineskip}
\subsection[Residue 4]{\(n\equiv4\pmod{12}\)}\label{sec:jointdisk}
For \(r=4\) our strip \(S\) contains \(12s+2=n-2\) vertices.
Its interior edges form the path from \(0\) to \(-2\)
obtained by omitting the first and last vertices of \(S\),
namely \(1\) and \(-3\).

We delete these edges and insert \(x\) as before. Since
\(-1\) is the only original vertex outside \(S\), the
complement now consists of this path, the edge \(\{-1,x\}\)
and the isolated vertices \(1,-3\). Deleting
\(\{1,0\},\{-2,-3\},\{-3,-1\}\) and \(\{x,1\}\) gives the
Hamiltonian cycle \((S,-1,x,1)\) in the complement.

\subsection[Residue 6]{\(n\equiv6\pmod{12}\)}\label{sec:six}

For \(r=6\) our strip contains only \(n-4\) vertices, so we
need one more vertex on the boundary before inserting \(x\).
The steps at \(u\) in \sect{sec:jointgraphs} are
\(11,-16,-1\), in order of residues modulo three.
Since \(-4\equiv2\pmod3\), we take the step \(-1\)
from \(-4\) to \(-5\), giving the face \((-4,-5,u)\).
As \(u\) lies outside \(S\), attaching this face along the
boundary edge \(\{-4,-5\}\) gives a disk with \(n-3\) distinct
vertices on its boundary, as shown in \journalref{Fig.}{figure:jointstrip}.
\par\medskip\noindent\begin{minipage}{\linewidth}\centering
\refstepcounter{figure}\label{figure:jointstrip}%
\pdfbookmark[3]{Figure \thefigure. The strip for residues 6 and 7}{diagram-jointstrip}%
\begin{tikzpicture}[x=.82mm,y=.61mm,line cap=round,line join=round,
    font=\small,text=ink,inner sep=0pt,outer sep=0pt,
    rim/.style={draw=ink,line width=.72pt},
    interior/.style={draw=stripviolet,line width=.93pt}]
  \definecolor{facegold}{HTML}{936A00}
  \foreach \r/\dy in {6/26,7/0}{
    \begin{scope}[yshift=\dy mm]
      \node[anchor=east] at (-5,6) {\(r=\r\)};
      \foreach \i in {0,...,15}
        \coordinate (p\i) at ({8.75*\i+(\i>7?16:0)},{12*mod(\i,2)});
   
      \fill[stripviolet!5] (p0)--(p1)--(p15)--(p14)--cycle;
      \foreach \a/\b/\c in {0/1/2,2/3/4,4/5/6,8/9/10,10/11/12,12/13/14}
        \fill[stripviolet!12] (p\a)--(p\b)--(p\c)--cycle;
      \draw[rim,dash pattern=on 1.5pt off 2pt] (p6)--(p8) (p7)--(p9);
      \node[text=stripviolet] at (73.625,6) {\(\cdots\)};
      \draw[rim] (p1)--(p0)--(p6) (p3)--(p7)
                 (p8)--(p14)--(p15)--(p13) (p9)--(p11);
      \draw[interior] (p1)--(p2)--(p3)--(p4)--(p5)--(p6)--(p7)
                      (p8)--(p9)--(p10)--(p11)--(p12)--(p13)--(p14);
  
      \foreach \a/\b/\xx/\letter/\firstcase in {1/3/17.5/v/7,11/13/121/u/6}{
        \ifnum\r<\firstcase\relax
          \draw[rim] (p\a)--(p\b);
        \else
          \coordinate (tip) at (\xx,24);
          \fill[facegold!24] (p\a)--(tip)--(p\b)--cycle;
          \draw[rim] (p\a)--(tip)--(p\b);
          \draw[interior] (p\a)--(p\b);
          \fill[ink] (tip) circle[radius=1.55pt];
          \node[above=4pt] at (tip) {\(\letter\)};
        \fi}
      \foreach \lab [count=\i from 0] in {1,0,3,5,2,4,7,6,-8,-9,-6,-4,-7,-5,-2,-3}{
        \fill[ink] (p\i) circle[radius=1.55pt];
        \ifodd\i
          \pgfmathtruncatemacro{\dx}{(\i==11||(\r==7&&\i==1))?-6:((\i==13||(\r==7&&\i==3))?6:0)}
          \node[above=3.7pt,xshift=\dx pt] at (p\i) {\(\lab\)};
        \else
          \node[below=3.7pt] at (p\i) {\(\lab\)};
        \fi}
    \end{scope}}
\end{tikzpicture}\par
\smallskip
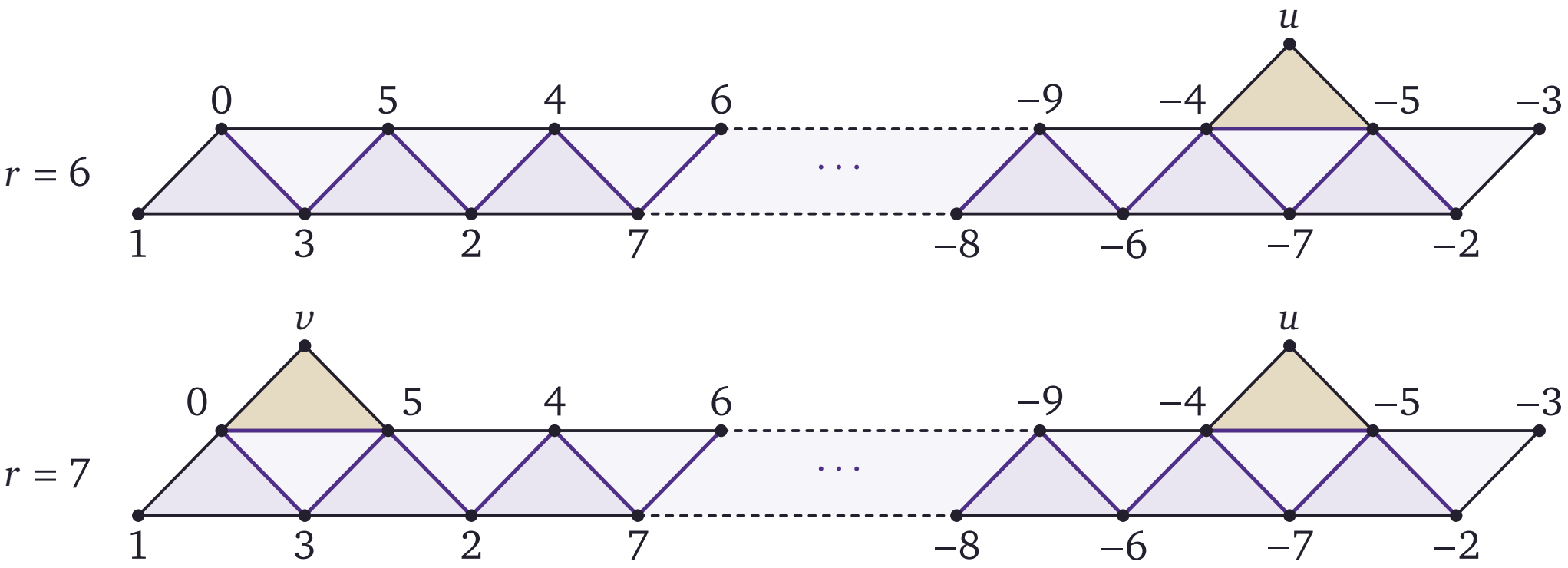
\footnotesize\textbf{Fig.~\thefigure.}\enspace The faces we attach to \(S\) are shown in gold.
\end{minipage}\par\medskip
We delete the interior edges of \(S\) together with
\(\{-4,-5\}\) and insert \(x\) in the resulting face,
joining it to every vertex on the boundary. Thus \(x\)
is nonadjacent only to \(-1\) and \(v\), and \(\{u,v\}\)
is still missing.

Since \(-4,-7,-5\) occur consecutively in \(S\), the
interior edges we deleted include \(\{-4,-7\}\) and
\(\{-7,-5\}\). Together with \(\{-4,-5\}\) they form
a triangle in the complement.
\Needspace{19\baselineskip}

\begingroup\compactdisplays[3pt]
For both \(r=6\) and \(r=7\) we break this triangle by
the same two flips. Since we use three rows, translating
\(F_1,F_2,F_3\) by \(-6\) gives three more faces
\[
\begin{aligned}
 F_1&=(1,3,0), &\qquad F_1-6&=(-5,-3,-6),\\
 F_2&=(3,5,0), &\qquad F_2-6&=(-3,-1,-6),\\
 F_3&=(3,2,5), &\qquad F_3-6&=(-3,-4,-1).
\end{aligned}
\]
Notice that \(F_1-6,F_2-6,F_3-6\) all contain \(-3\).
Since our strip ends with \(-5,-2,-3\) and the face
we attached does not contain \(-3\), the only face at \(-3\)
removed upon introducing \(x\) was \(\{-5,-2,-3\}\).
Thus all three faces remain and form
the pentagon shown on the left in \journalref{Fig.}{figure:pentagon}.
We may therefore perform both flips within this pentagon
without changing any edge incident with \(x\).

\par\medskip\noindent\begin{minipage}{\linewidth}\centering
\refstepcounter{figure}\label{figure:pentagon}%
\pdfbookmark[3]{Figure \thefigure. The same pentagon in both cases}{diagram-pentagon}%
\begin{tikzpicture}[x=1mm,y=1mm,line cap=round,line join=round,
    font=\small,text=ink,inner sep=0pt,outer sep=0pt,
    rim/.style={draw=ink,line width=.72pt},
    removed/.style={draw=stripviolet,line width=.93pt},
    inserted/.style={draw=flipgold,line width=.93pt}]
  \definecolor{flipgold}{HTML}{936A00}
  \foreach \stage in {0,1,2}{
    \begin{scope}[xshift=\stage*56.5mm]
      \foreach \pt/\xx/\yy/\lab/\pos in {
          a/-16.4/12.5/-5/left,b/-8.6/0/-6/below,c/8.6/0/-1/below,
          d/16.4/12.5/-4/right,e/0/21.25/-3/above}{
        \coordinate (\pt) at (\xx,\yy);
        \node[\pos=3.95pt] at (\pt) {$\lab$};}
      \def\boundary{(a)--(b)--(c)--(d)--(e)--cycle}
      \ifcase\stage
        \fill[stripviolet!5] \boundary;
        \draw[removed] (b)--(e)--(c);
      \or
        \fill[ink!3] \boundary;
        \draw[removed] (b)--(e);
        \draw[inserted] (b)--(d);
      \or
        \fill[flipgold!5] \boundary;
        \draw[inserted] (a)--(d)--(b);
      \fi
      \draw[rim] \boundary;
      \foreach \pt in {a,b,c,d,e} \fill[ink] (\pt) circle[radius=1.55pt];
    \end{scope}}
  \foreach \xx in {28.25,84.75}
    \draw[ink,-{Stealth[length=5.6pt,width=4.65pt]},line width=.73pt]
      ({\xx-3.85},8.55)--({\xx+3.85},8.55);
\end{tikzpicture}\par
\smallskip
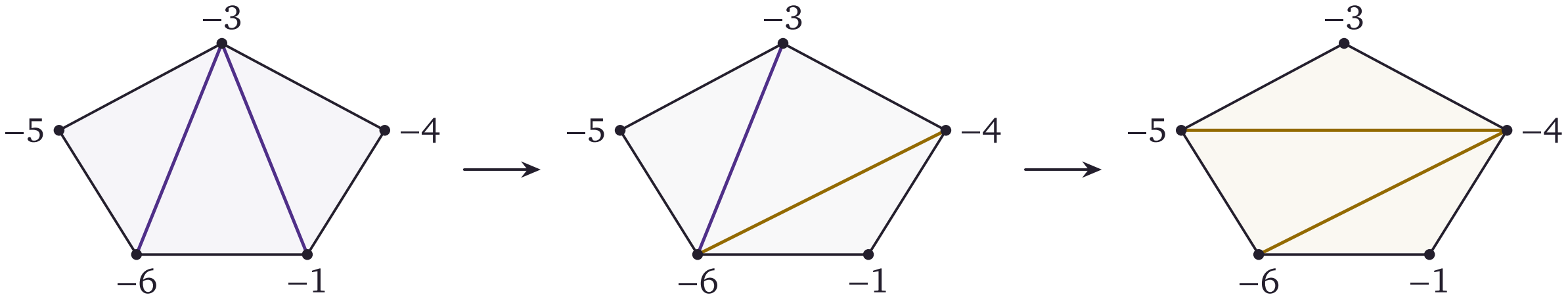
\footnotesize\textbf{Fig.~\thefigure.}\enspace We replace the two diagonals at \(-3\) by those at \(-4\).
\end{minipage}\par\medskip
Both \(\{-6,-4\}\) and \(\{-4,-5\}\) were interior edges
of the disk and are now missing. We first flip
\(\{-3,-1\}\) to \(\{-6,-4\}\). The two faces at
\(\{-3,-6\}\) now have third vertices \(-4\) and \(-5\),
so we may flip \(\{-3,-6\}\) to \(\{-4,-5\}\), as shown
in \journalref{Fig.}{figure:pentagon}.

Write \(S=(1,0,3,P,-4,-7,-5,-2,-3)\), where \(P\)
denotes the portion of our strip from \(5\) through
\(-6\). Thus for \(r=6\) the missing edges now
form precisely the three paths
\begin{equation}\label{eq:sixpaths}
 (1),\qquad (-4,-7,-5,-2),\qquad (0,3,P,-3,-1,x,v,u).
\end{equation}
Deleting \(\{1,-4\},\{-2,0\}\) and \(\{u,1\}\) joins
these three paths into a single Hamiltonian cycle in
the complement, completing the case \(r=6\).
\par\endgroup

\subsection[Residue 7]{\(n\equiv7\pmod{12}\)}\label{sec:seven}

For \(r=7\) our strip contains only \(n-5\) vertices, so we
need two more. We again have the face \((-4,-5,u)\), and the
step \(0\to5\) at \(v\) gives us the face \((0,5,v)\).
Since \(\{0,5\}\) is also a boundary edge of \(S\) and \(v\)
lies outside \(S\), our strip together with both faces again
forms a disk with \(n-3\) distinct vertices on its boundary,
as shown in \journalref{Fig.}{figure:jointstrip}.

We delete the interior edges of this disk and insert \(x\)
as in \sect{sec:six}. The only vertices nonadjacent to \(x\)
are \(-1\) and \(w\). Since the face attached at \(v\) does
not contain \(-3\), we may perform the same two flips.

The complement now consists of the three paths
in~\eqref{eq:sixpaths}, with \(x,v,u\) replaced by
\(x,w,u,v\) in the third path, together with two additional
edges. The edge \(\{v,w\}\) was already missing,
and \(\{0,5\}\) was deleted when we removed the interior edges of the disk. So, these edges complete the triangles on
\(u,v,w\) and \(0,3,5\), respectively, as shown in
\journalref{Fig.}{figure:sevenpaths}.

\par\medskip\noindent\begin{minipage}{\linewidth}\centering
\refstepcounter{figure}\label{figure:sevenpaths}%
\pdfbookmark[3]{Figure \thefigure. The missing edges for residue 7}{diagram-seven-paths}%
\begin{tikzpicture}[x=1mm,y=1mm,line join=round,line cap=round,
    font=\small,text=ink,inner sep=0pt,outer sep=0pt,
    pathpart/.style={draw=ink,line width=.72pt},
    lost/.style={draw=stripviolet,line width=1.2pt},
    gained/.style={draw=flipgold,line width=1.2pt}]
  \definecolor{flipgold}{HTML}{936A00}

  \foreach \stage/\titletext in {0/Before,1/After}{
    \begin{scope}[yshift=-\stage*14mm]
      \node[font=\small\scshape,anchor=east] at (-5.5,0) {\titletext};
      \foreach \lab/\xx [count=\i from 0] in {
          1/0,v/12,u/20,w/28,x/37,-1/46,-3/55,-6/64,
          5/82,0/90,3/98,-2/110,-5/120,-7/130,-4/140}{
        \pgfmathtruncatemacro{\peak}{(\stage==0)&&((\i==2)||(\i==9))}
        \ifnum\peak=1
          \coordinate (p\i) at (\xx,7.3);
          \node[above=3.6pt] at (p\i) {$\lab$};
        \else
          \coordinate (p\i) at (\xx,0);
          \node[below=4.25pt,text height=1.5ex] at (p\i) {$\lab$};
        \fi}
      \draw[pathpart] (p1)--(p2)--(p3)--(p4)--(p5)--(p6)--(p7)
        (p8)--(p9)--(p10) (p11)--(p12)--(p13)--(p14);
      \draw[pathpart,dash pattern=on 2.25pt off 2.1pt] (p7)--(p8);
      \ifnum\stage=0
        \draw[lost] (p1)--node[below=4.25pt,text=stripviolet,font=\footnotesize]{(a)} (p3)
                    (p8)--node[below=4.25pt,text=stripviolet,font=\footnotesize]{(b)} (p10);
      \else
        \draw[gained] (p0)--node[above=4.25pt,text=flipgold,font=\footnotesize]{(b)} (p1)
                      (p10)--node[above=4.25pt,text=flipgold,font=\footnotesize]{(a)} (p11);
      \fi
      \foreach \i in {0,...,14}\fill[ink] (p\i) circle[radius=1.55pt];
    \end{scope}}
\end{tikzpicture}\par
\smallskip
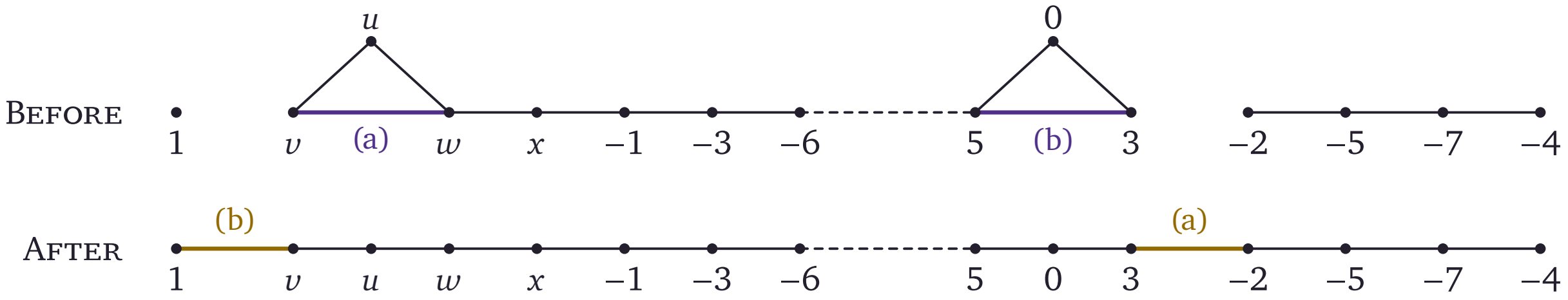
\footnotesize\textbf{Fig.~\thefigure.}\enspace The complement for \(r=7\). The dashed segment follows the strip from \(-6\) to \(5\). Labels (a) and (b) refer to \journalref{Fig.}{figure:sevenflips}.
\end{minipage}\par\medskip
The steps \(-2\to3\) at \(v\) and \(3\to-2\) at \(w\)
give the two faces at \(\{-2,3\}\). Thus we may restore
\(\{v,w\}\) as in \journalref{Fig.}{figure:sevenflips}(a),
breaking the triangle on \(u,v,w\) and joining \(-2\)
to \(3\) in the complement.

Since \(3\) now has degree three in the complement, we
choose to restore \(\{3,5\}\). The two flips in
\journalref{Fig.}{figure:sevenflips}(b) break the triangle
on \(0,3,5\) and join the isolated vertex \(1\) to \(v\)
in the complement.
\par\medskip\noindent\begin{minipage}{\linewidth}\centering
\refstepcounter{figure}\label{figure:sevenflips}%
\pdfbookmark[3]{Figure \thefigure. The last three flips for residue 7}{diagram-seven-flips}%
\begin{tikzpicture}[x=0.7mm,y=0.77mm,line cap=round,line join=round,
    font=\small,text=ink,inner sep=0pt,outer sep=0pt,
    rim/.style={draw=ink,line width=.72pt},
    diagonal/.style={line width=1.05pt},
    flip/.style={draw=ink,-{Stealth[length=5.6pt,width=4.65pt]},line width=.73pt}]
  \definecolor{flipgold}{HTML}{936A00}
  \tikzset{outer left/.style={above=4.5pt,xshift=-3.5pt},
           outer right/.style={above=4.5pt,xshift=3.5pt}}
  \begin{scope}[xshift=-70mm]
    \node at (-18mm,0) {(a)};
    \foreach \shift/\shadecol in {0/stripviolet,32/flipgold}{
      \begin{scope}[xshift=\shift mm]
        \draw[rim,fill=\shadecol!10] (0,12)--(16,0)--(0,-12)--(-16,0)--cycle;
        \ifnum\shift=0
          \draw[diagonal,stripviolet] (0,12)--(0,-12);
        \else
          \draw[diagonal,flipgold] (-16,0)--(16,0);
        \fi
        \foreach \lab/\xx/\yy/\where in
            {-2/0/12/above,3/0/-12/below,v/-16/0/outer left,w/16/0/outer right}{
          \fill[ink] (\xx,\yy) circle[radius=1.55pt];
          \node[\where=4pt] at (\xx,\yy) {$\lab$};}
      \end{scope}}
    \draw[flip] (13.4mm,0)--(18.6mm,0);
  \end{scope}

  \node at (-19mm,0) {(b)};
  \foreach \stage/\leftcol/\rightcol in
      {0/stripviolet/stripviolet,1/flipgold/stripviolet,2/flipgold/flipgold}{
    \begin{scope}[xshift=\stage*32mm]
      \foreach \side/\shadecol in {-1/\leftcol,1/\rightcol}{
        \begin{scope}[xscale=\side]
          \draw[rim,fill=\shadecol!10]
            (0,12) .. controls (7,12) and (13,6) .. (16,0)
                   .. controls (13,-6) and (7,-12) .. (0,-12)
                   -- (5.5,0) -- cycle;
        \end{scope}}
      \ifnum\stage=0
        \draw[diagonal,stripviolet]
          (0,12) .. controls (-13,7.5) and (-13,-7.5) .. (0,-12);
      \else
        \draw[diagonal,flipgold] (-16,0)--(-5.5,0);
      \fi
      \ifnum\stage=2
        \draw[diagonal,flipgold]
          (0,12) .. controls (13,7.5) and (13,-7.5) .. (0,-12);
      \else
        \draw[diagonal,stripviolet] (5.5,0)--(16,0);
      \fi
      \foreach \lab/\xx/\yy/\where in
          {6/0/12/above,8/0/-12/below,3/-16/0/outer left,
           5/-5.5/0/right,1/5.5/0/left,v/16/0/outer right}{
        \fill[ink] (\xx,\yy) circle[radius=1.55pt];
        \node[\where=4pt] at (\xx,\yy) {$\lab$};}
    \end{scope}}
  \foreach \xx in {16,48}
    \draw[flip] ({(\xx-2.6)*1mm},0)--({(\xx+2.6)*1mm},0);
\end{tikzpicture}\par
\medskip
\footnotesize\textbf{Fig.~\thefigure.}\enspace
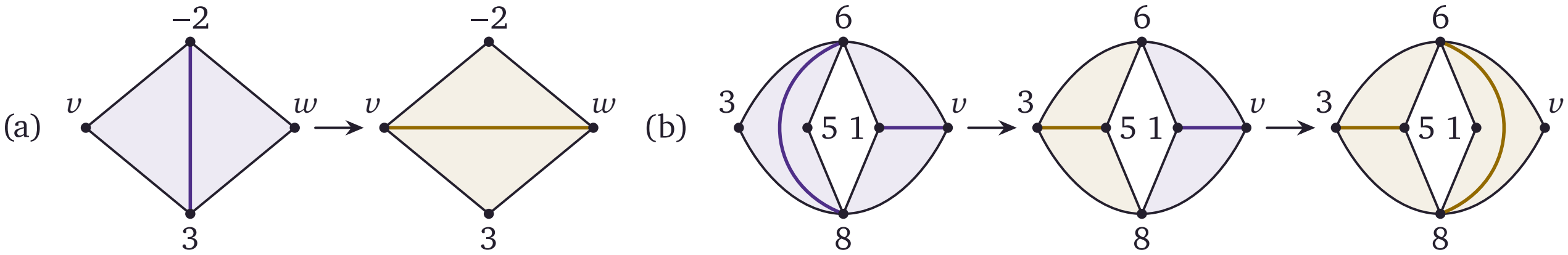
In (a) we restore \(\{v,w\}\). In (b) we restore \(\{3,5\}\) as in \journalref{Fig.}{figure:move}.
\end{minipage}\par\medskip
The two faces at \(\{6,8\}\) are \(F_2+3=(6,8,3)\) and
\(F_3+3=(6,5,8)\). Since \(6\) and \(8\) occur three
places apart in \(S\), neither face belongs to our strip.
Thus both faces remain after we insert \(x\). Since
\(\{3,5\}\) is missing, we may flip \(\{6,8\}\) to
\(\{3,5\}\).

The two faces at \(\{1,v\}\) are \((8,1,v)\)
and \((1,6,v)\). Neither face was affected by the preceding
flips. Now that we have deleted \(\{6,8\}\), we may flip
\(\{1,v\}\) to \(\{6,8\}\).

Thus the missing edges form the Hamiltonian path shown
in \journalref{Fig.}{figure:sevenpaths}. Deleting the edge
\(\{1,-4\}\) joining its endpoints completes the case \(r=7\).

\Needspace{12\baselineskip}
\section[Two flips before insertion for residue 3]{Two flips before insertion for \(n\equiv3\pmod{12}\)}\label{sec:three}
\begingroup\compactdisplays[5pt]
Let \(n=12s+3\), \(s\geq4\), and put \(M=n-3=12s\).
As for residue \(6\), we begin with a triangular embedding
of \(K_{n-1}\) with a single edge \(\{u,v\}\) missing.
We take our strip through the \(M\) vertices other than
\(u\) and \(v\), say \(w_0,w_1,\ldots,w_{M-1}\) in this order. 

Since \(u\) and \(v\) are the two vertices outside our
strip, the Hamiltonian path \(P\) in
\journalref{Lemma}{lem:strip} must join \(u\) to \(v\).
But \(P\) must also contain the missing edge \(\{u,v\}\)
and would therefore consist of this edge alone.

Suppose instead that the only edge missing from \(K_{n-1}\)
were \(\{w_{M-1},w_0\}\). We could then apply
\journalref{Lemma}{lem:strip} with \(P=(u,w_1,\ldots,w_{M-2},w_{M-1},w_0,v)\).

We therefore use the two flips of \sect{sec:move} to
restore \(\{u,v\}\) and delete \(\{w_{M-1},w_0\}\)
without changing our strip, before inserting \(x\). For this construction we use an index-4 current graph and put \(a=4s+1\). We take the first
four vertices of our strip to be
\[
             (w_0,w_1,w_2,w_3)=(0,a,a+2,2)
\]
and obtain the remaining vertices by taking
\(w_{i+4}=w_i+4\). Since the first four vertices have
residues \(0,1,3,2\) modulo four, respectively, each
element of \(\Z_M\) occurs precisely once in our strip.
Thus we have \(\ell=h=d=4\) in~\eqref{eq:block} and need
only prescribe the first four faces of our strip, namely
\begin{equation}\label{eq:threefaces}
 f_0=(0,a,a+2),\quad f_1=(a,2,a+2),\quad
 f_2=(a+2,2,4),\quad f_3=(2,a+4,4).
\end{equation}
Taking successive differences around these faces gives
the outgoing currents at the four purple vertices
\(\mathbf{34}_0,\mathbf{35}_1,\mathbf{36}_3,\mathbf{37}_2\)
of \journalref{Fig.}{figure:three}, respectively.

Since our strip begins with \(0,a\) and ends with
\(a-2,-2\), the edge we wish to delete is \(\{0,-2\}\).
Subtracting four from each vertex of \(f_2\) and \(f_3\),
we obtain the two faces at this edge, namely
\((a-2,-2,0)\) and \((-2,a,0)\).

Before we can flip \(\{0,-2\}\) to \(\{a,a-2\}\), we
must first remove \(\{a,a-2\}\). We therefore prescribe
the faces \((a,a-2,u)\) and \((a-2,a,v)\) so that we
may flip this edge to \(\{u,v\}\). By~\eqref{eq:letter}
we require the steps \(a\to a-2\) at \(u\) and
\(a-2\to a\) at \(v\). Since \(a\equiv1\) and
\(a-2\equiv3\pmod4\), we require the outgoing currents
\((-2)_{[1]}\) at \(\mathbf{u}\) and \(2_{[3]}\)
at \(\mathbf{v}\).

The four columns below give the outgoing currents at
\(\mathbf{u}\) and \(\mathbf{v}\) in rows \([0],[1],[2],[3]\),
respectively.
\begin{equation}\label{eq:threeletters}
\begin{array}{c@{\qquad}c@{\qquad}c@{\qquad}c@{\qquad}c}
  \mathbf{u} & -4s-3 & -2 & -4s-2 & 3-4s \\
  \mathbf{v} & 3     & 1  & -2    & 2.
\end{array}
\end{equation}

\par\endgroup
\input{residue_3.tex}
\clearpage

From~\eqref{eq:threeletters} we see that the subscripts
at \(\mathbf{u}\) and \(\mathbf{v}\) occur in the cyclic
orders \(0,1,3,2\) and \(0,3,1,2\), respectively.
In four steps we add \(-4\) and \(4\), respectively,
modulo \(12s\). Thus, by \journalref{Lemma}{lem:letter}, we
obtain a single rotation at each of \(u\) and \(v\).

From \sect{sec:ladder} we have \(p_i\equiv i+2s+1\pmod4\)
and \(q_i=i\). At each of the \(60\) ordinary vertices
outside the ladder the outgoing currents in cyclic order
have the subscripts in (ii) of \journalref{Lemma}{lem:numerical}
and sum to zero in \(\Z_M\).

The integers from \(1\) to \(6s\) missing from the five intervals
of \journalref{Lemma}{lem:ladder} are exactly
\[
 [1,3],\quad [2s-4,2s],\quad [3s-2,3s],\quad
 [4s-3,4s+3],\quad [5s,5s+2],\quad \{6s\}.
\]
Each of the \(21\) integers other than \(6s\) occurs with
both signs precisely once in each row. As in \sect{sec:one},
\(6s\) occurs only once in each row. Thus we have \(43\)
darts in each row outside the ladder.

Beginning with \(u_0=2s+1\) and using~\eqref{eq:passages},
we record the successive entries into the ladder, inserting
\(u\) and \(v\) where they occur in each log. Since the subscripts
depend only on \(s\) modulo four, we trace each row for
\mbox{\(s\equiv0,1,2,3\pmod4\)}, obtaining the same table
in all four cases.
\begin{center}
\setlength{\tabcolsep}{9pt}\renewcommand{\arraystretch}{1.32}
\begin{tabular}{@{}cl@{}}
\toprule
Row & Ladder entries and positions of \(u\) and \(v\)\\
\midrule
\([0]\) & \(u_0\xrightarrow{4}\ell_0\xrightarrow{4}{-\ell_m}\xrightarrow{1}{-u_m}\xrightarrow{5}u\xrightarrow{18}v\xrightarrow{11}u_0\)\\
\([1]\) & \(u_0\xrightarrow{16}\ell_0\xrightarrow{3}{-\ell_m}\xrightarrow{1}{-u_m}\xrightarrow{16}u\xrightarrow{1}v\xrightarrow{6}u_0\)\\
\([2]\) & \(u_0\xrightarrow{18}u\xrightarrow{3}\ell_0\xrightarrow{4}{-\ell_m}\xrightarrow{1}{-u_m}\xrightarrow{13}v\xrightarrow{4}u_0\)\\
\([3]\) & \(u_0\xrightarrow{1}v\xrightarrow{1}u\xrightarrow{15}\ell_0\xrightarrow{3}{-\ell_m}\xrightarrow{1}{-u_m}\xrightarrow{22}u_0\)\\
\bottomrule
\end{tabular}
\end{center}
Following the gold edge of \journalref{Fig.}{figure:three}
from \(\mathbf{u}\) to \(\mathbf{v}\), we read \(u,-2,v\)
consecutively in row \([1]\). Since \(a\equiv1\pmod4\),
we therefore have \(u,a-2,v\) consecutively in the rotation
at \(a\).

In each row the four entries into the ladder belong to a
single circuit and the six counts sum to \(43\). Thus by
\journalref{Lemma}{lem:ladder} we have a single circuit whose
log contains \(u,v\) and each nonzero element of \(\Z_M\)
precisely once. Hence we obtain a triangular embedding of
\(K_{n-1}\) with \(\{u,v\}\) missing.

We now perform the two flips of \journalref{Fig.}{figure:move}.
Neither changes our strip, since the two faces removed by
the first contain \(u\) and \(v\), respectively, and those
removed by the second contain both ends of our strip.
Thus the only edge missing from \(K_{n-1}\) is now
\(\{0,-2\}=\{w_0,w_{M-1}\}\). We may therefore apply
\journalref{Lemma}{lem:strip} with the path \(P\) given above.

\Needspace{12\baselineskip}
\section{Obtaining a Hamiltonian path in the complement}\label{sec:short}
For \(n\equiv2,10,11\pmod{12}\) we begin with a
triangulation on all \(n\) vertices. Since \(k(n)=1\),
it suffices to obtain a Hamiltonian path in the complement
(see \sect{sec:strip}).

Put \(M=n-2\). We label the vertices of \(K_n\) by
\(u,v\) and the elements of \(\Z_M\). The \(n-1\) edges
missing from our initial triangulation are \(\{u,v\}\)
and the \(M\) edges
\[
             \{i,i+q\},\qquad i\in\Z_M,
\]
where \(2q\ne0\) in \(\Z_M\). We choose \(q\) so that
these edges form two vertex-disjoint cycles of equal
length for residues \(2\) and \(10\) and a Hamiltonian
cycle of \(K_M\) for residue \(11\).

Since \(i\) is adjacent to neither \(i+q\) nor \(i-q\), we
modify (iii) of \journalref{Lemma}{lem:numerical} by omitting
\(q\) and \(-q\) from each log and including \(u\) and \(v\)
once each. For \(i\equiv p\pmod d\), each remaining dart
\(i\to i+\alpha\) still corresponds to precisely one dart
carrying \(\alpha_{[p]}\). Thus the argument at each ordinary
vertex is unchanged.

For residues \(2\) and \(10\) we use two flips to break the
two cycles in the complement and join the resulting paths
through \(u\) and \(v\).

\Needspace{12\baselineskip}
\subsection{Joining two cycles in the complement}\label{sec:twoandten}\label{sec:fourtriangles}

In both cases we choose \(q\) so that \(\gcd(M,q)=2\).
Thus one of the two cycles in the complement consists of
the even vertices of \(\Z_M\) and the other of the odd
vertices.

Suppose that for some odd \(a\) our triangulation contains
a strip of triangles through \(a-q,u,0,a,v,q\) in this order.
Then \(\{0,q\}\) and \(\{a-q,a\}\) belong to different cycles.

The first two faces of our strip share the edge
\(\{0,u\}\) and have third vertices \(a-q\) and \(a\).
Thus we may flip \(\{0,u\}\) to \(\{a-q,a\}\).
Similarly, the last two faces share the edge \(\{a,v\}\)
and have third vertices \(0\) and \(q\), so we may flip
\(\{a,v\}\) to \(\{0,q\}\), as shown in
\journalref{Fig.}{figure:short}.

\par\medskip\noindent\begin{minipage}{\linewidth}\centering
\refstepcounter{figure}\label{figure:short}%
\pdfbookmark[3]{Figure \thefigure. The strip of four triangles}{diagram-short}%
\begin{tikzpicture}[x=1mm,y=1mm,line cap=round,line join=round,
    font=\small,text=ink,inner sep=0pt,outer sep=0pt,
    rim/.style={draw=ink,line width=.72pt},
    diagonal/.style={line width=.93pt}]
  \definecolor{flipgold}{HTML}{936A00}
  \foreach \stage in {0,1}{
    \begin{scope}[xshift=\stage*85mm]
      \foreach \lab [count=\i from 0] in {a-q,u,0,a,v,q}{
        \coordinate (p\i) at ({13*\i},{12-12*mod(\i,2)});
        \ifodd\i \node[below=3.95pt,text height=1.5ex] at (p\i) {$\lab$};
        \else    \node[above=3.95pt,text depth=.4ex] at (p\i) {$\lab$};\fi}
      \def\boundary{(p0)--(p1)--(p3)--(p5)--(p4)--(p2)--cycle}
      \ifnum\stage=0\relax
        \fill[stripviolet!5] \boundary;
        \draw[diagonal,stripviolet] (p1)--(p2) (p3)--(p4);
      \else
        \fill[flipgold!5] \boundary;
        \draw[diagonal,flipgold] (p0)--(p3) (p2)--(p5);
      \fi
      \draw[rim] \boundary (p2)--(p3);
      \foreach \i in {0,...,5} \fill[ink] (p\i) circle[radius=1.55pt];
    \end{scope}}
  \draw[ink,-{Stealth[length=5.6pt,width=4.65pt]},line width=.73pt] (69.5,6)--(80.5,6);
\end{tikzpicture}
\par\medskip
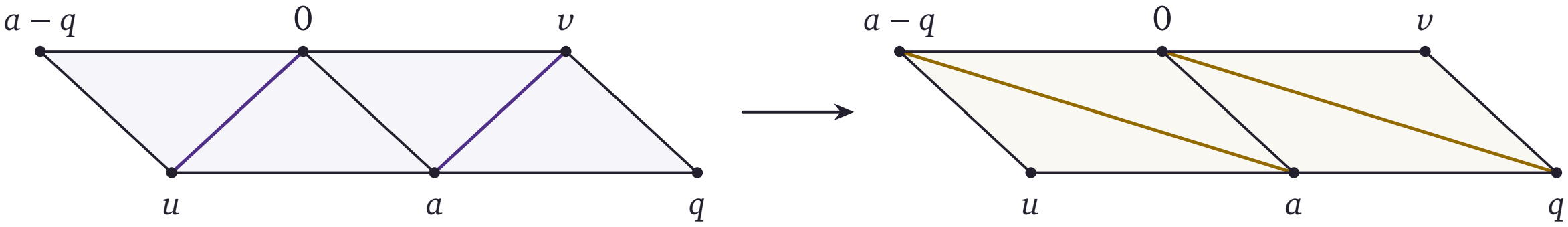
\footnotesize\textbf{Fig.~\thefigure.}\enspace The two flips for residues \(2\) and \(10\).
\end{minipage}\par\medskip
Since the two quadrilaterals have disjoint interiors,
neither flip affects the other. In the complement we now have a path from \(q\) to \(0\)
through all the even vertices and a path from \(a\) to \(a-q\)
through all the odd vertices.

The edges \(\{0,u\},\{u,v\}\) and \(\{v,a\}\) join
these two paths into the Hamiltonian~path
\begin{equation}\label{eq:shortpath}
               q,2q,\ldots,-q,0,u,v,a,a+q,\ldots,a-q.
\end{equation}

\Needspace{14\baselineskip}
By~\eqref{eq:letter} the four faces of our strip in
\journalref{Fig.}{figure:short} require the steps
\begingroup\compactdisplays
\[
     a-q\to0\to a\quad\text{at }u,\qquad
     q\to a\to0\quad\text{at }v.
\]
For both residues we use an index-4 current graph and take
\(a\equiv1\) and \(q\equiv2\pmod4\). Since \mbox{\(a-q\equiv3\pmod4\)},
the corresponding outgoing currents are
\[
 (q-a)_{[3]},\ a_{[0]}\quad\text{at }\mathbf{u},
 \qquad
 (a-q)_{[2]},\ (-a)_{[1]}\quad\text{at }\mathbf{v}.
\]
In~\eqref{eq:twoletters} and~\eqref{eq:tenletters} we list
the outgoing currents in order of subscripts \(0,1,2,3\).
Each current at \(\mathbf{u}\) is congruent to \(1\) modulo
four and each at \(\mathbf{v}\) to \(-1\). Thus the subscripts
occur in the cyclic orders \(0,1,2,3\) and \(0,3,2,1\),
respectively. Since the currents sum to \(-4\) at
\(\mathbf{u}\) and \(4\) at \(\mathbf{v}\), we have a
single rotation at each of \(u\) and \(v\) by
\journalref{Lemma}{lem:letter}.

\subsection[Residue 2]{\(n\equiv2\pmod{12}\)}\label{sec:two}
Let \(n=12s+2\), \(s\geq4\), so that \(M=12s\).
Take \(q=-2\) and, as in \sect{sec:three}, put
\(a=4s+1\). Thus \(\gcd(M,q)=2\) and \(a-q=4s+3\).
We~take
\begin{equation}\label{eq:twoletters}
\begin{array}{c@{\qquad}rrrr}
 \mathbf{u}&4s+1&1-4s&4s-3&-4s-3\\
 \mathbf{v}&-4s-1&-4s-1&4s+3&4s+3.
\end{array}
\end{equation}

In \journalref{Fig.}{figure:two} the purple dart from
\(\mathbf{u}\) to \(\mathbf{v}\) carries \(a_{[0]}\)
and its reverse \((-a)_{[1]}\), giving the two middle
faces of our strip. The currents
\((-4s-3)_{[3]}\) at \(\mathbf{u}\) and \((4s+3)_{[2]}\)
at \(\mathbf{v}\) give the first and last faces, respectively.

The currents \(\pm4s\) at the four leaves give triangular
faces by the argument in \sect{sec:one}. We take the ladder
and its currents from \sect{sec:three}.

\input{residue_2.tex}
\clearpage

We now verify that the current graph in \journalref{Fig.}{figure:two}
gives a triangular embedding of \(K_{12s+2}\) with only
\(\{u,v\}\) and \(\{i,i-2\}\), \(i\in\Z_M\), missing.
With \(p_i\equiv i+2s+1\pmod4\) and \(q_i=i\), the outgoing
currents at each of the \(56\) ordinary vertices outside the
ladder satisfy (ii) of \journalref{Lemma}{lem:numerical}.

Outside the ladder each row has the same currents as in
\sect{sec:three} except for \(\pm2\), giving \(43-2=41\) darts.
Tracing each row from \(u_0=2s+1\), we obtain the same
table for \mbox{\(s\equiv0,1,2,3\pmod4\)}.
\begingroup\small
\begin{center}
\setlength{\aboverulesep}{1.5pt}\setlength{\belowrulesep}{1.5pt}
\setlength{\tabcolsep}{9pt}\renewcommand{\arraystretch}{1.12}
\begin{tabular}{@{}cl@{}}
\toprule
Row & Ladder entries and positions of \(u\) and \(v\)\\
\midrule
\([0]\) & \(u_0\xrightarrow{4}\ell_0\xrightarrow{4}{-\ell_m}\xrightarrow{1}{-u_m}\xrightarrow{12}u\xrightarrow{1}v\xrightarrow{19}u_0\)\\
\([1]\) & \(u_0\xrightarrow{4}v\xrightarrow{1}u\xrightarrow{19}\ell_0\xrightarrow{5}{-\ell_m}\xrightarrow{1}{-u_m}\xrightarrow{11}u_0\)\\
\([2]\) & \(u_0\xrightarrow{17}v\xrightarrow{12}\ell_0\xrightarrow{4}{-\ell_m}\xrightarrow{1}{-u_m}\xrightarrow{6}u\xrightarrow{1}u_0\)\\
\([3]\) & \(u_0\xrightarrow{6}\ell_0\xrightarrow{2}u\xrightarrow{15}v\xrightarrow{3}{-\ell_m}\xrightarrow{1}{-u_m}\xrightarrow{14}u_0\)\\
\bottomrule
\end{tabular}
\end{center}
\endgroup
In each row the four entries into the ladder occur in a
single circuit and the six counts sum to \(41\). Thus by
\journalref{Lemma}{lem:ladder} each row gives a single circuit
whose log contains \(u,v\) and each nonzero element of
\(\Z_M\) other than \(\pm2\) precisely once.

The two flips of \journalref{Fig.}{figure:short} give the
Hamiltonian path in~\eqref{eq:shortpath}. Since \(q=-2\),
we need only delete \(\{-2,a+2\}\).

\subsection[Residue 10]{\(n\equiv10\pmod{12}\)}\label{sec:ten}
Let \(n=12s+10\), \(s\geq3\), so that \(M=12s+8\).
Put \(q=4s+2\). Since \(M=3q+2\) and \(q\) is even,
we have \(\gcd(M,q)=2\). Taking \(a=-q-1\) gives
\mbox{\(2a\equiv q\pmod M\)}, so that \(q-a\equiv a\pmod M\).
Thus both required steps at \(u\) are \(-q-1\) and
both at \(v\) are~\(q+1\).~We take
\begin{equation}\label{eq:tenletters}
\begin{array}{c@{\qquad}rrrr}
 \mathbf{u}&-q-1&q-1&q-1&-q-1\\
 \mathbf{v}&1-q&q+1&q+1&1-q.
\end{array}
\end{equation}

In \journalref{Fig.}{figure:ten} the purple dart from
\(\mathbf{u}\) to \(\mathbf{v}\) carries \((-q-1)_{[0]}\)
and its reverse \((q+1)_{[1]}\). These give the two middle
faces of our strip, and \((-q-1)_{[3]}\) and \((q+1)_{[2]}\)
give the first and last, respectively.

To obtain the two cycles in the complement described in
\sect{sec:twoandten}, we omit \(\pm q=\pm(4s+2)\) from
each log. Taking \(\ell_0=-4s-5\) in~\eqref{eq:ladder},
we obtain
\[
 \ell_{2j}=-4s-5-j,\qquad \ell_{2j+1}=-6s-2+j.
\]
Thus the absolute values of the currents on the lower rail
are precisely the integers in \([4s+5,5s+2]\) and
\([5s+5,6s+2]\).
\input{residue_10.tex}

Here \(p_i\equiv i+1\pmod4\) and \(q_i=i\).
At each of the \(44\) ordinary vertices outside the ladder
the outgoing currents satisfy (ii) of \journalref{Lemma}{lem:numerical}.
The integers from \(1\) to \(6s+4\) missing from the five
intervals of \journalref{Lemma}{lem:ladder} are
those in
\[
 [1,2],\quad [2s-2,2s+2],\quad [3s+1,3s+2],\quad
 [4s+1,4s+4],\quad [5s+3,5s+4],\quad [6s+3,6s+4].
\]
Apart from \(4s+2\) and \(6s+4\), each of these integers
occurs once with each sign in each row. Counting \(6s+4\)
only once, we have \(31\) darts in each row outside the
ladder.

Since \(m=2s-5\) is odd, we leave the ladder with
\(\ell_m=-5s-5\) when we enter with \(u_0=2s+3\). Tracing each row for
\mbox{\(s\equiv0,1,2,3\pmod4\)}, we obtain the same table
in all four cases.
\begingroup\small
\begin{center}
\setlength{\aboverulesep}{1.5pt}\setlength{\belowrulesep}{1.5pt}
\setlength{\tabcolsep}{9pt}\renewcommand{\arraystretch}{1.12}
\begin{tabular}{@{}cl@{}}
\toprule
Rows & Ladder entries and positions of \(u\) and \(v\)\\
\midrule
\([0],[2]\) & \(u_0\xrightarrow{4}{-\ell_m}\xrightarrow{10}{-u_m}\xrightarrow{5}u\xrightarrow{1}v\xrightarrow{10}\ell_0\xrightarrow{1}u_0\)\\
\([1],[3]\) & \(u_0\xrightarrow{8}v\xrightarrow{1}u\xrightarrow{8}{-\ell_m}\xrightarrow{10}{-u_m}\xrightarrow{3}\ell_0\xrightarrow{1}u_0\)\\
\bottomrule
\end{tabular}
\end{center}
\endgroup
The six counts in each row sum to \(31\). Thus, as in \sect{sec:two},
we have a single circuit in each row whose log contains \(u,v\)
and each nonzero element of \(\Z_M\) other than \(\pm q\)
precisely once.

After the two flips of \journalref{Fig.}{figure:short},
the Hamiltonian path in~\eqref{eq:shortpath} has endpoints
\(q\) and \(a-q\equiv-a=q+1\pmod M\).
We need only delete \(\{q,q+1\}\).
\par\endgroup

\clearpage
\subsection[Residue 11]{\(n\equiv11\pmod{12}\)}\label{sec:eleven}

Let \(n=12s+11\), \(s\geq4\), so that \(M=12s+9\).
Taking \(q=1\), the complement consists of the Hamiltonian
cycle of \(K_M\) given by \(0,1,\ldots,M-1,0\) and the
edge \(\{u,v\}\).

\begingroup\compactdisplays
The two flips of \journalref{Fig.}{figure:short} would
remove \(\{0,1\}\) and \(\{a-1,a\}\) from the same cycle
in the complement. Since \(a\) and \(0\) would be the ends
of the path \(a,a+1,\ldots,M-1,0\), joining them through
\(u\) and \(v\) would give another cycle.

We instead add back the edges \(\{0,1\},\{2,3\}\) and \(\{7,8\}\)
in our embedding. Removing these three edges from our
original cycle in the complement leaves the paths
\[
       (1,2),\qquad (3,4,5,6,7),\qquad (8,9,\ldots,M-1,0).
\]
We can join these paths by the edges \(\{0,2\},\{8,u\},\{u,v\}\)
and \(\{v,7\}\), as in \journalref{Fig.}{figure:elevenpaths}.

\par\smallskip\noindent\begin{minipage}{\linewidth}\centering
\refstepcounter{figure}\label{figure:elevenpaths}%
\pdfbookmark[3]{Figure \thefigure. Opening one cycle}{diagram-eleven-paths}%
\begin{tikzpicture}[x=1mm,y=1mm,line join=round,line cap=round,
    font=\small,text=ink,inner sep=0pt,outer sep=0pt,
    pathpart/.style={draw=ink,line width=.72pt},
    lost/.style={draw=stripviolet,line width=1.26pt},
    gained/.style={draw=flipgold,line width=1.26pt},
    kept/.style={draw=uvgreen,line width=1.55pt},
    omitted/.style={pathpart,dash pattern=on 2.25pt off 2.1pt}]
  \definecolor{flipgold}{HTML}{936A00}
  \definecolor{uvgreen}{HTML}{237326}

  \node[font=\small\scshape,anchor=east] at (-14,0) {Before};
  \foreach \pt/\lab/\xx/\yy/\pos in {
      0/0/16/10/above,1/1/43/10/above,2/2/70/10/above,
      3/3/97/10/above,4/4/124/10/above,5/5/137/0/right,
      6/6/124/-10/below,7/7/102/-10/below,8/8/72/-10/below,
      9/9/56/-10/below,10/10/40/-10/below,
      n/{M-2}/16/-10/below,m/{M-1}/3/0/left}{
    \coordinate (p\pt) at (\xx,\yy);
    \node[\pos=4.25pt] at (p\pt) {$\lab$};}
  \draw[pathpart] (p1)--(p2) (p3)--(p4)
    .. controls (131.18,10) and (137,5.52) .. (p5)
    .. controls (137,-5.52) and (131.18,-10) .. (p6)--(p7)
    (p8)--(p9)--(p10)
    (pn) .. controls (8.82,-10) and (3,-5.52) .. (pm)
         .. controls (3,5.52) and (8.82,10) .. (p0);
  \draw[omitted] (p10)--(pn);
  \draw[lost] (p0)--(p1) (p2)--(p3) (p7)--(p8);
  \foreach \i in {0,...,10,m,n}\fill[ink] (p\i) circle[radius=1.55pt];

  \foreach \h in {0,-26.5}{
    \begin{scope}[yshift=\h mm]
      \coordinate (u) at (81,0);
      \coordinate (v) at (93,0);
      \ifdim\h mm<0pt
        \node[font=\small\scshape,anchor=east] at (-14,-10) {After};
        \foreach \pt/\lab/\xx in {
            1/1/0,2/2/8,0/0/18,m/{M-1}/29,n/{M-2}/42,
            10/10/56,9/9/64,8/8/72,7/7/102,6/6/111.5,
            5/5/121,4/4/130.5,3/3/140}{
          \coordinate (q\pt) at (\xx,-10);
          \node[below=4.25pt,text height=1.5ex] at (q\pt) {$\lab$};}
        \draw[pathpart] (q1)--(q2) (q0)--(qm)--(qn) (q10)--(q9)--(q8)
          (q7)--(q6)--(q5)--(q4)--(q3);
        \draw[omitted] (qn)--(q10);
        \draw[gained] (q2)--(q0) (q8)--(u) (v)--(q7);
        \foreach \i in {0,...,10,m,n}\fill[ink] (q\i) circle[radius=1.55pt];
      \fi
      \draw[kept] (u)--(v);
      \foreach \i in {u,v}{
        \fill[uvgreen] (\i) circle[radius=1.85pt];
        \node[above=4.25pt,text=uvgreen,font=\small\boldmath] at (\i) {$\i$};}
    \end{scope}}
\end{tikzpicture}\par
\medskip
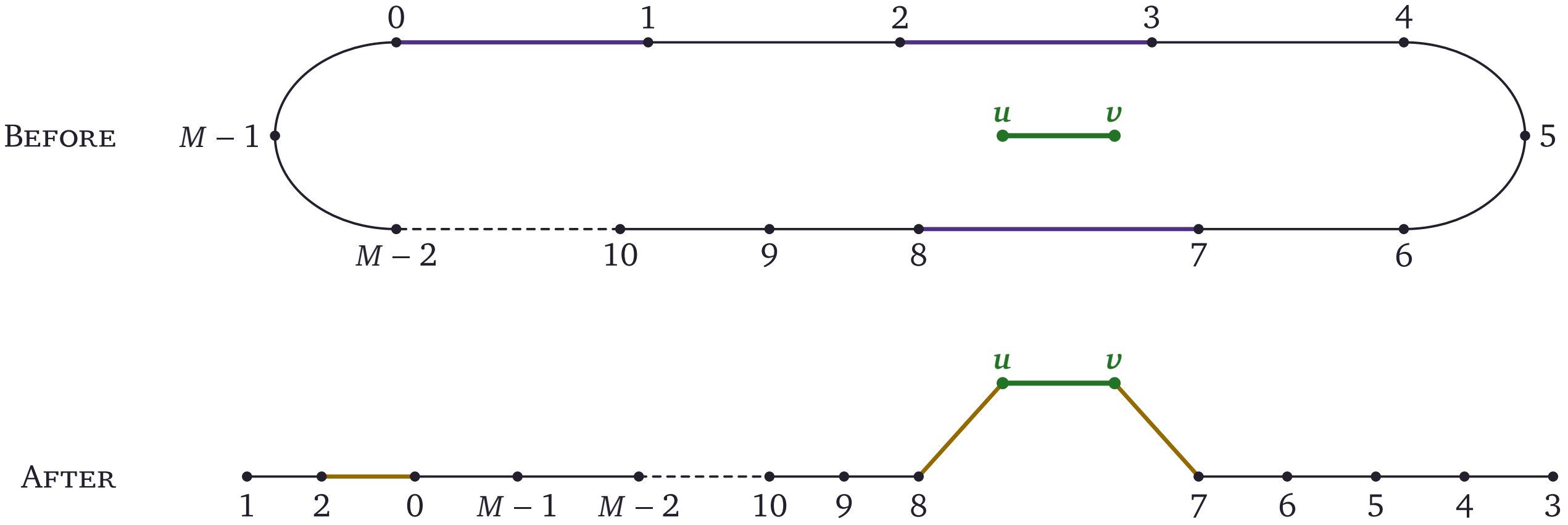
\footnotesize\textbf{Fig.~\thefigure.}\enspace The complement for \(r=11\). The three flips replace the purple edges with the gold edges.
The separate edge \(\{u,v\}\), shown in green, becomes the middle edge of the subpath \(8,u,v,7\).
The dashed segment represents \(M-2,M-3,\ldots,10\).
\end{minipage}\par\smallskip

We therefore perform the following three flips
\[
          \{8,u\}\longmapsto\{0,1\},\qquad
          \{7,v\}\longmapsto\{2,3\},\qquad
          \{0,2\}\longmapsto\{7,8\}.
\]
Thus it suffices to construct a triangular embedding
containing a strip of triangles through the vertices
\(1,u,8,0,2,7,v,3\)
in this order. Indeed, the first two faces of our strip
share the edge \(\{8,u\}\), the last two share
\(\{7,v\}\) and the two remaining faces share
\(\{0,2\}\).

By~\eqref{eq:letter}, to obtain the first two and last
two faces we require the steps
\[
          0\to8\to1\quad\text{at }u,\qquad
          2\to7\to3\quad\text{at }v.
\]
The two remaining faces are
\begin{equation}\label{eq:elevenfaces}
                         (2,0,7),\qquad(0,2,8).
\end{equation}

In \journalref{Fig.}{figure:elevengraph} the currents
\(\pm(3s+2)\) are absent from each log. We relabel \(i\)
by \(4i\). Since \(4(3s+2)=M-1\), the missing edges
\(\{i,i+3s+2\}\) become \(\{4i,4i-1\}\).
As \(M\) is odd, \(4i\) runs through all of \(\Z_M\),
so these edges form the cycle \(0,1,\ldots,M-1,0\).
Since \(4i\equiv i\pmod3\), the subscripts are unchanged.

After relabelling, the steps at \(u\) and \(v\), in order
of subscripts \(0,1,2\), are
\[
                (8,2,-7)\qquad\text{and}\qquad(-4,-4,5),
\]
respectively. Notice that each step is congruent to
\(-1\) modulo three, so that in both cases the subscripts
occur in the cyclic order \(0,2,1\). The sums of the
steps at \(u\) and \(v\) are \(3\) and \(-3\), respectively.
Thus by \journalref{Lemma}{lem:letter} we obtain a single
rotation at each of \(u\) and \(v\).
\par\endgroup

\input{residue_11.tex}

We return to the original labels of
\journalref{Fig.}{figure:elevengraph}. Here \(p_i\equiv i+s-1\pmod3\)
and \(q_i=i\). At each of the \(46\) ordinary vertices
outside the ladder the outgoing currents satisfy (ii) of
\journalref{Lemma}{lem:numerical}.

The integers from \(1\) to \(6s+4\) missing from the five intervals
of \journalref{Lemma}{lem:ladder} are exactly those in
\[
 [1,4],\quad [2s-2,2s+3],\quad [3s+1,3s+4],\quad
 [4s+2,4s+4],\quad [5s+2,5s+5],\quad [6s+3,6s+4].
\]
Each of these integers except \(3s+2\) occurs once with
each sign in each row, giving \(44\) darts per row outside
the ladder.

Since \(m=2s-7\) is odd, we leave the ladder with
\(\ell_m=5s+1\) when we enter with \(u_0=2s+4\). Tracing each row for
\mbox{\(s\equiv0,1,2\pmod3\)}, we obtain the same table
in all three cases.
\begin{center}
\setlength{\tabcolsep}{9pt}\renewcommand{\arraystretch}{1.32}
\begin{tabular}{@{}cl@{}}
\toprule
Row & Ladder entries and positions of \(u\) and \(v\)\\
\midrule
\([0]\) & \(u_0\xrightarrow{4}{-\ell_m}\xrightarrow{1}v\xrightarrow{2}u\xrightarrow{16}\ell_0\xrightarrow{18}{-u_m}\xrightarrow{3}u_0\)\\
\([1]\) & \(u_0\xrightarrow{4}{-\ell_m}\xrightarrow{12}u\xrightarrow{12}v\xrightarrow{11}\ell_0\xrightarrow{2}{-u_m}\xrightarrow{3}u_0\)\\
\([2]\) & \(u_0\xrightarrow{4}{-\ell_m}\xrightarrow{2}v\xrightarrow{13}u\xrightarrow{1}\ell_0\xrightarrow{21}{-u_m}\xrightarrow{3}u_0\)\\
\bottomrule
\end{tabular}
\end{center}
The six counts in each row sum to \(44\). Thus we again
have a single circuit in each row whose log contains
\(u,v\) and each nonzero element of \(\Z_M\) other than
\(\pm(3s+2)\) precisely once.

We now check the six faces of our strip. Beginning with
the edge joining \(\mathbf{1}_2\) and \(\mathbf{2}_0\), we read
\(6s+4,3s+4\) at \(\mathbf{1}_2\) and \(-6s-4,-6s-3\) at
\(\mathbf{2}_0\). Multiplying by four gives \(-2,7\)
and \(2,6\), respectively. Starting at \(2\) in the first
case and \(0\) in the second gives the two faces in~\eqref{eq:elevenfaces}.

At \(\mathbf{u}\) the currents \(2_{[0]},(-3s-4)_{[2]}\)
become \(8,-7\) upon relabelling, giving \(0\to8\to1\).
Similarly, at \(\mathbf{v}\) the currents
\((-3s-1)_{[2]},(-1)_{[1]}\) become \(5,-4\),
giving \(2\to7\to3\).

\begingroup
\linespread{0.962}\selectfont
\begingroup\compactdisplays[3pt]
Since the three edges we wish to flip have pairwise
disjoint endpoints, no two belong to a common triangular
face. Thus none of the flips affects either of the others.
The other diagonals, \(\{0,1\}\), \(\{2,3\}\) and
\(\{7,8\}\), belong to the cycle in the complement,
so we may insert them without duplicating an edge.
Performing the three flips, we obtain the Hamiltonian path
\[
            1,2,0,M-1,M-2,\ldots,8,u,v,7,6,5,4,3
\]
in the complement. Thus we need only delete \(\{1,3\}\) to obtain
\(K_n-C_n\).
\par\endgroup

\section{Proof of the main theorem}\label{sec:embedding}

As noted in \sect{sec:intro}, Sun settled the case
\(n=12s\) and Gross and Alpert the case \(n=12s+9\).
For the remaining ten residue classes, we first consider
the values of \(s\) in the ranges given in
\journalref{Table}{tab:ladders}.

In Sections~\ref{sec:graphs}--\ref{sec:short} we obtained
\(K_n-C_n\) in each case by deleting \(k(n)\) edges from
a triangulation on \(n\) vertices. By~\eqref{eq:excess}
this triangulation had
\[
   \frac{n(n-3)}{2}+k(n)=3n-6+6L(n)
\]
edges and hence, by Euler's formula, genus \(L(n)\).
Thus our embedding of \(K_n-C_n\) attains the lower
bound~\eqref{eq:lower}.

\begingroup\compactdisplays[3pt]
For \(33\) of the remaining \(35\) values of \(n\),
PAGE~\cite{PAGE} found an embedding of \(K_n-C_n\) of
genus \(L(n)\). For \(n=7\) and \(n=10\), PAGE ruled
out embeddings of genus \(L(n)\) and found one of genus
\(L(n)+1\) in each case.\footnote{The results of these computations and all \(35\)
embeddings are available at
\url{https://github.com/austinulrigg/kn-cn-genus}.
We also give our current graphs together with a Lean program
for checking the currents, subscripts and circuit logs.}
Thus
\[
   \ga(K_7-C_7)=1 \qquad\text{and}\qquad
   \ga(K_{10}-C_{10})=3. \tag*{\qedsymbol}
\]
\par\endgroup

\section{Further directions}

Ringel and Youngs~\cite{Ringel,RingelYoungs} determined the
genus of \(K_n\). For even \(n\), Jungerman and
Ringel~\cite{JR} and Sun~\cite[Section~4]{Sun} determined
the genus of \(K_n\) with a perfect matching removed.
Thus we know the genus of every \((n-1)\)-regular and
every \((n-2)\)-regular graph on \(n\) vertices.

The complement of an \((n-3)\)-regular graph on \(n\)
vertices is a \(2\)-factor of \(K_n\). Starting with
\(C_n\), we may obtain any such \(2\)-factor by splitting
off one cycle at a time.

\begin{proposition}\label{prop:onehandle}
Let \(n\geq11\) and let \(F\) be a \(2\)-factor of \(K_n\)
consisting of \(k\) cycles. Then
\[
              L(n)\leq\ga(K_n-F)\leq L(n)+k-1.
\]
\end{proposition}
\begin{proof}
Since \(F\) has \(n\) edges, Euler's formula gives the
lower bound. For the upper bound we begin with an
embedding of \(K_n-C_n\) of genus \(L(n)\), which
exists by \journalref{Theorem}{thm:main}.

Let \((v_1,\ldots,v_m,v_1)\) be a cycle in the
complement. To replace it by the two cycles
\[
 (v_1,\ldots,v_j,v_1)\qquad\text{and}\qquad
 (v_{j+1},\ldots,v_m,v_{j+1}),
\]
where \(3\leq j\leq m-3\), we delete
\(\{v_1,v_j\}\) and \(\{v_{j+1},v_m\}\) from our
graph and restore \(\{v_j,v_{j+1}\}\) and
\(\{v_m,v_1\}\). At each of these four vertices the new edge takes the
place of the deleted edge in the rotation.

Only the faces containing either of the two deleted
edges can change. Thus we lose at most four faces and
gain at least one. Hence we have at most three fewer
faces than before. Since the numbers of vertices and
edges are unchanged, it follows from Euler's formula
that the number of faces has the same parity as before. Thus the genus is increased by at most one.

Starting with \(C_n\) in the complement, we split off
cycles of the prescribed lengths one at a time. After
\(k-1\) such splits the remaining cycle has the length
of the last cycle of \(F\). Thus we have obtained an
embedding of \(K_n-F\) of genus at most \(L(n)+k-1\).
\end{proof}

When \(k=1\) the two bounds coincide. At the other
extreme, suppose \(F\) consists entirely of triangles,
so that \(k=n/3\). Then \(K_n-F\) is the complete
multipartite graph with \(n/3\) parts of size three.
For \(n\equiv21\pmod{24}\), Costa, Pasotti and
Pellegrini~\cite[Theorem~1.3(2)]{CPP} give a triangular
embedding of this graph, so again we attain the lower
bound.

Do we in fact have
\[
                   \ga(K_n-F)=\ceil{\frac{n^2-9n+12}{12}}
\]
for every \(2\)-factor \(F\) of \(K_n\) and all
sufficiently large \(n\)?

Mohar and Thomassen~\cite[Problem~4.4.10A]{MT} ask whether
there is a constant \(0<c<1\) such that every graph on
\(n\) vertices and \(m\) edges with minimum degree at least
\(cn\) and \(m\equiv3n\pmod6\) admits a triangular embedding
in an orientable surface. As Sun~\cite[Problem~2.4]{SunMatching}
points out, we may equivalently ask whether, for some
\(0<c<1\), the minimum degree condition alone suffices to
attain the lower bound given by Euler's formula. Since
\(K_n-F\) is \((n-3)\)-regular and \(n-3\geq cn\) for all
sufficiently large \(n\), an affirmative answer would
settle our question as well.

\Needspace{20\baselineskip}
\section*{Acknowledgements}
This material is based upon work supported by the National Science Foundation \mbox{Graduate}
Research Fellowship Program under Grant Numbers DGE~2146752 and
DGE~2637800. Any opinions, findings,
and conclusions or recommendations expressed in this material are those of the author(s)
and do not necessarily reflect the views of the \mbox{National Science Foundation}.

\par\endgroup
\section*{Declaration of generative AI and AI-assisted technologies in the manuscript preparation process.}
{\raggedright\itshape
The principal mathematical ideas, constructions, and proof strategies
presented in this paper are our own. In the course of this research,
we used ChatGPT, Codex, and Claude Code to explore possible proof
strategies and assist with exploratory computations. Building on our
preliminary investigations with PAGE, we also used Codex to help write
scripts for brute-force searches for assignments of currents to edges
outside the ladders.

In preparing the manuscript, we used these tools to assist with
\LaTeX{} formatting and the preparation of diagrams from our notes,
descriptions, and sketches. We also used them to identify potential
mathematical and typographical errors, which we independently assessed
and corrected as appropriate. We reviewed and verified the AI-generated
code and mathematical suggestions used in this work and take full
responsibility for the contents of the paper.\par}

\clearpage
\phantomsection
\end{document}